\documentclass[a4paper,reqno,11pt]{amsart}
\usepackage{mathrsfs}
\usepackage[all]{xy}
\usepackage{txfonts}
\usepackage{amsfonts}
\usepackage{amssymb}
\usepackage{amsfonts,amsmath,amsthm,amssymb,stmaryrd,color}
\usepackage[numbers,sort&compress]{natbib}
\usepackage[colorlinks, linkcolor=blue, anchorcolor=green, citecolor=red]{hyperref}

\usepackage{lmodern}
\usepackage{xpatch}
\xpatchcmd{\proof}{\itshape}{\bfseries}{}{}

\newtheorem{Theorem}{Theorem}[section]
\newtheorem{Lemma}{Lemma}[section]
\newtheorem{Proposition}{Proposition}[section]
\newtheorem{Remark}{Remark}[section]

\numberwithin{equation}{section}
\usepackage[left=1 in, right=1 in,top=1 in, bottom=1 in]{geometry}

\def\XXint#1#2#3{{\setbox0=\hbox{$#1{#2#3}{\int}$ }
		\vcenter{\hbox{$#2#3$ }}\kern-.6\wd0}}

\DeclareMathOperator{\diver}{div}
\DeclareMathOperator{\cur}{curl}

\newcommand{\Rt}{\mathbb{R}^2}

\newcommand{\na}{\nabla}

\newcommand{\De}{\Delta}
\newcommand{\al}{\alpha}
\newcommand{\pa}{\partial}
\newcommand{\ga}{\gamma}
\usepackage{color}

\makeatletter
\@namedef{subjclassname@2020}{\textup{2020} Mathematics Subject Classification}
\makeatother

\allowdisplaybreaks

\begin{document}

	\title[  The 2D incompressible magneto-micropolar fluids ]{\bf G\MakeLowercase{lobal well-posedness of the 2}D \MakeLowercase{incompressible magneto-micropolar fluid system with zero magnetic diffusion and zero angular viscosity}}
	\date{\today}
	\author{Chengfei Ai$^{*}$}
	\address{School of Mathematics and Statistics, Yunnan University,  Kunming, Yunnan 650091, China.}
	\email[C.F. Ai]{aicf5206@163.com}
	
	\author{Xiangyang Duan}
	\address{School of Mathematics and Statistics, Yunnan University, Kunming, Yunnan 650091, China.}
	\email[X.Y. Duan]{xyduan1121@163.com}

    \author{Zhong Tan}
	\address{School of Mathematical Sciences, Xiamen University, Xiamen, Fujian 361005, China.}
	\email[Z. Tan]{tan85@xmu.edu.cn}
	
	\thanks{$^\ast$Corresponding author: Chengfei Ai, aicf5206@163.com}
	
	\begin{abstract}
		In this paper, under the assumption that the initial data is close to equilibrium states with nontrivial background magnetic field, we prove the global existence and stability of strong solutions for two-dimensional incompressible magneto-micropolar fluid equations with zero magnetic diffusion and zero angular viscosity in the whole space $\mathbb{R}^{2}$. The novelty of our results lie in that, by relying only on pure $H^{s}$ energy estimates and the intrinsic \(L^2\) time-decay mechanism of the system, we can remove the $L^1$ integrability requirement and the negative-order Sobolev norm assumption on the initial data. Specifically, by introducing partial Els\"{a}sser variables, we can capture the dispersive effect of Alfv\'{e}n waves in the dissipation-favorable direction. Then, using the pseudo-negative-derivative estimate techniques and the stabilizing effect of the nontrivial background magnetic field, we overcome the critical time-decay obstacle arising from the lack of negative-order Sobolev norm, which enable us to establish effective uniform estimates for these energy functionals. Our analysis further reveals that, in the absence of magnetic diffusion, angular viscosity and Diophantine condition, the stabilizing mechanism of the background magnetic field and the intrinsic wave structure of the system can suppress singularity formation.
	\end{abstract}
	
	
	\maketitle

	\section{\bfseries Introduction and main results}\label{se1}
\subsection{Introduction}
\ \ \ \\

The magneto-micropolar model was originally introduced by Ahmadi and Shahinpoor \cite{Ahmadi-Shahinpoor1974}, probing the motion of an incompressible, electrically
conducting micropolar fluids in the presence of a magnetic field. For incompressible fluids, the governing equations are the incompressible magnetohydrodynamic (MHD) equations coupled with the angular momentum equation, which can be described in $\mathbb{R}^{3}$ as follows:
	\begin{equation}\label{1.1}
		\begin{cases}
			\partial_tU+U\cdot\nabla U-B\cdot\nabla B+\nabla P=(\mu+\chi)\Delta U+2\chi(\nabla \times W),\\
			\partial_tW+U\cdot\nabla W+4\chi W=\gamma\Delta W+\kappa\nabla\diver W+2\chi(\nabla \times U),\\
			\partial_tB-\nu\Delta B+U\cdot\nabla B-B\cdot\nabla U=0, \\
			\diver U=\diver B=0, \qquad\qquad (x,t)\in\mathbb{R}^{3}\times\mathbb{R}^{+},
		\end{cases}
	\end{equation}
	where $U=(U_{1}(x,t),U_{2}(x,t),U_3(x,t))$ represents the velocity of the fluids, $W=(W_{1}(x,t), \\ W_{2}(x,t), W_3(x,t))$ represents the micro-rotational velocity of the fluids, $P=P(x,t)=(\tilde{P}+\frac{|B|^{2}}{2})(x,t)$ denotes the total pressure with the hydrostatic pressure $\tilde{P}$. $B=(B_{1}(x,t),B_{2}(x,t), \\B_3(x,t))$ represents the magnetic field. The parameters $\mu>0,\chi>0,\nu>0$ are associated with the properties of the materials: $\mu$ represents the Newtonian kinematic viscosity, $\chi$ represents the vortex viscosity and $\nu$ represents the magnetic diffusion viscosity. $\gamma\geq0, \kappa\geq0$ are spin viscosity and gyroviscosity respectively.\\
	\indent In particular, if the effect of micro-rotation field $W$ is negligible and $\chi=0$, then the system (\ref{1.1}) is reduced to the incompressible magnetohydrodynamics (MHD) system. The MHD system is of great importance in practical mathematical applications, which describes the dynamics of the velocity and magnetic fields in electrically conducting fluids such as liquid metals, plasmas and salt water (see, e.g., \cite{Davidson2001,Sermange1983}). On the other hand, when the magnetic field $B$ is neglected, then the system (\ref{1.1}) is reduced to the micropolar fluids, which are fluids with micro rotation effect. Some typical examples include polymeric fluids, blood under certain circumstances and liquid crystals consisting of dumbbell molecules and other examples of fluid particles (see, e.g., \cite{Eringen1966,L1999}). Furthermore, when $B=0, W=0$, then the system (\ref{1.1}) is reduced to the incompressible Navier-Stokes equations (see, e.g., \cite{Temam1977}). Recently, there are many important mathematical analysis results concerning these three classes of fluid dynamical models (see, e.g., \cite{Brandolese-Busuioc2026,Cao-Wu2011,Cao-Wu2025,Jiang2019,Wu-Zhu2026,He2018,Lei-Lin2011,Yamazaki2019}). \\
	\indent Owing to their extensive physical applications and significance in mathematical analysis, many important results have been obtained for the magneto-micropolar fluid equations. Specifically, M.A. Rojas-Medar \cite{Rojas1997} established the existence, uniqueness of local strong solution in bounded domain for both the two-dimensional and three-dimensional cases. Subsequently, the global weak solutions were obtained in \cite{Rojas1998}, and the global well-posedness of strong solution with small initial data was also established for 3D case in \cite{Ortega1999}. Recently, some considerable important results are mainly concerned with the global well posedness, regularity and large time behavior of solutions for the system  with full dissipation, partial dissipation and fractional dissipation (see, e.g., \cite{Lin2024,Liu-Zhong2024,Ma2018,Qiao2027,Shang-Wu2021,Wang2021,Wang2025,Wang2026,Xu2012,Zhang2018,Zhai-Wu-Xu2025,Zhong2021,Zu2026}). Among the many works focusing on various types of partial dissipation, Lin et al. \cite{Linliu2024} considered the stability for the 2D incompressible magneto-micropolar fluid equations with vertical dissipation, horizontal magnetic diffusion, and horizontal vortex viscosity, which reveals that some background magnetic fields can stabilise electrically conducting fluids. Making full use of the Diophantine condition and the wave structures hidden in the magneto-micropolar system, Zhai et al. \cite{Zhai-Wu-Xu2025} proved the global well-posedness and time decay rates of smooth solutions for the three-dimensional inhomogeneous incompressible magneto-micropolar fluid equations on the periodic domain with dissipation acting only in the velocity equation. Subsequently, Qiao et al. \cite{Qiao2027} obtain an important extension of the results for the compressible case in \cite{Zhai-Wu-Xu2025}. The authors prove the global existence for the 3D inhomogeneous incompressible system on the periodic domain with large initial density. Their insightful results further reveal  how a background magnetic field satisfying the Diophantine condition generates a stabilizing mechanism that prevents singularity formation, despite the absence of magnetic and angular dissipation. \\
	\indent In our analysis, we take $\nu=\ga=\kappa=0$ and assume that $U=(u_1,u_2,0)=(u,0),B=(\mathfrak{b}_{1},\mathfrak{b}_{2},0)=(\mathfrak{b},0),W=(0,0,w)$, where $u,\mathfrak{b}$ are two dimensional vector fields and $w$ is a scalar function. Moreover, it is easy to see that $\nabla \times U=(0,0,\cur u)=(0,0,\partial_1 u_2 -\partial_2 u_1),$ and $\nabla\times W=(\partial_2 w,-\partial_1 w,0)=-(\nabla^{\perp}w,0)$, then system (\ref{1.1}) can be rewritten as follows:
	\begin{equation}\label{1.2}
		\begin{cases}
			\partial_tu+u\cdot\nabla u+\nabla p=(\mu+\chi)\Delta u+\mathfrak{b}\cdot\nabla \mathfrak{b} -2\chi\nabla^{\perp} w,\\
			\partial_tw+ w\cdot\nabla w+4\chi w=2\chi \cur u,\\
			\partial_t\mathfrak{b} +u\cdot\nabla \mathfrak{b}=\mathfrak{b}\cdot\nabla u, \\
			\diver u=\diver \mathfrak{b}=0, \qquad\qquad (x,t)\in\mathbb{R}^{2}\times\mathbb{R}^{+},\\
			(u, w, \mathfrak{b})(x,t)\mid_{t=0}=(u_0(x), w_0(x), \mathfrak{b}_0(x)).
		\end{cases}
	\end{equation}
It is important to mention that, in the absence of magnetic and angular dissipation, there are no previous results on the global existence of classical solutions to magneto-micropolar fluid equations \eqref{1.2} in the whole space.  The main difficulty is that the Diophantine condition and the Poincar\'{e}'s inequality fail to hold for the whole-space setting, the methods from \cite{Qiao2027,Zhai-Wu-Xu2025} cannot be applied to the whole-space setting. Recently, Ding-Pan-Zhu developed a new method in \cite{Ding-Pan-Zhu} and removed the requirements on the negative Sobolev norm and  the $L^1$ integrability requirement on the initial data by introducing partial Els\"{a}sser variables, anisotropic dissipation estimate techniques. Then the authors successfully established the global existence of smooth solutions to the two-dimensional incompressible MHD equations without magnetic diffusion in the usual $H^2(\Rt)$ norm. Inspired by the new methods in \cite{Ding-Pan-Zhu}, we will generalize the results in \cite{Ding-Pan-Zhu} to the 2D incompressible magneto-micropolar system with zero resistivity(magnetic diffusion) and zero angular viscosity. However, compared with the results in  \cite{Ding-Pan-Zhu}, we have to tackle new additional difficulties arising from the system \eqref{1.2}, which are caused by the strong coupling between the velocity field, the micro-rotational velocity field, and the magnetic field. To overcome these difficulties, we fully exploit the dispersive effects of Alfv\'{e}n waves, the stabilizing effect of the nontrivial background magnetic field, and the strong nonlinear coupling between the magnetic field and the velocity field. This enables us to redistribute the viscous dissipation, so that dissipation occurs along favorable directions ($x_{1}$-direction) for both the velocity and magnetic fields. Furthermore, we can capture the desired temporal decay rates of the magnetic field, velocity field and micro-rotational velocity field, which guarantees the global existence and stability of strong solutions to the system \eqref{1.2}. \\
\subsection{Main results}
\ \ \ \\	
	\indent In order to establish the global existence of strong solutions to the system \eqref{1.2}, we first need to make an appropriate transformation of the system \eqref{1.2}. Clearly, it is easy to know that a steady solution of system \eqref{1.2} is given by $$\tilde{u}=(0,0),\qquad \tilde{w}=0,\qquad \tilde{\mathfrak{b}}=(1,0).$$
	Let $(u, w, b)=(u,w,\mathfrak{b}-\tilde{\mathfrak{b}})$ be the perturbation around a constant equilibrium state $(\tilde{u}, \tilde{w}, \tilde{\mathfrak{b}})$, then the system \eqref{1.2} can be reformulated as:
	\begin{equation}\label{1.3}
		\begin{cases}
			\partial_tu+u\cdot\nabla u+\nabla p=(\mu+\chi)\Delta u+b\cdot\nabla b -2\chi\nabla^{\perp} w+\partial_1 b,\\
			\partial_tw + u\cdot\nabla w+4\chi w=2\chi \cur u,\\
			\partial_tb +u\cdot\nabla b=b\cdot\nabla u+\partial_1 u, \\
			\diver u=\diver b=0, \qquad\qquad (x,t)\in\mathbb{R}^{2}\times\mathbb{R}^{+},\\
        (u,w,b)(x,t)\mid_{t=0}=(u_{0}(x),w_{0}(x),b_{0}(x)).
		\end{cases}
	\end{equation}
	
	\indent\textbf{Notation.} In this paper, we use $a\lesssim b$ to denote an estimate of the form $a\leq C b$ and $a\gtrsim b$ to denote an estimate of the form $a\geq C b$. Here $C>0$ is a universal positive constant which may vary from line to line. Let $\nabla^{k}=\partial_{x}^{k}$ with an integer $k\geq0$ be the usual spatial derivatives of order $k$. Furthermore, for $s<0$ or $s$ is not a positive integer, $\nabla^{s}$ stands for $\Lambda^{s}$, that is, $\nabla^{s}f=\Lambda^{s}f:=\mathscr{F}^{-1}(|\xi|^s\mathscr{F}f),$
	where $\mathscr{F}$ is the usual Fourier transform operator and $\mathscr{F}^{-1}$ is its inverse (see e.g., \cite{Bahouri-Chemin-Danchin2011}). We use $\dot{H}^s(\mathbb{R}^n)$ $(s\in\mathbb{R})$ to denote the homogeneous Sobolev spaces on $\mathbb{R}^n$ with the norm $\|\cdot\|_{\dot{H}^s}$ defined by $\|f\|_{\dot{H}^s}:=\|\Lambda^sf\|_{L^2}$. Furthermore, $H^s(\mathbb{R}^n)$ and $L^{p}(\mathbb{R}^n)$ are the usual Sobolev and Lebesgue spaces with the norm $\|\cdot\|_{H^s}$ and the norm $\|\cdot\|_{L^{p}}$, respectively. For simplicity, we do not distinguish functional spaces when scalar-valued or vector-valued functions are involved. Throughout the paper, $\left\langle f_{1},f_{2}\right\rangle_{X}$ denotes the $X$-inner product of $f_{1}$ and $f_{2}$, and $\|(u,w,b)\|_{H^{s}}=\|u\|_{H^{s}}+\|w\|_{H^{s}}+\|b\|_{H^{s}},~ \text{for any}~s\geq0.$\\
	\indent Now we are in a position to present the main result.
	\begin{Theorem}\label{th1.1}
		Let $\mu, \chi>0$ and $\lambda=\min{\{\mu,\frac{8\mu\chi}{\mu+2\chi}}\}$, supposing that the Cauchy problem \eqref{1.3}  with initial data $(u_0,w_0,b_0)\in H^{2}({\mathbb{R}^2})\cap L^{\infty}(\mathbb{R}^2)$ satisfying $\diver u_0=\diver b_0=0$. There exists a sufficiently small constant $\epsilon>0$ such that if
		\begin{equation}\label{1.5}
			\|u_0\|_{H^{2}({\mathbb{R}^2})}+\|w_0\|_{H^{2}({\mathbb{R}^2})}+\|b_0\|_{H^{2}({\mathbb{R}^2})}\leq \epsilon,
		\end{equation}
		then the system \eqref{1.3} has a unique global classical solution $(u,w,b)$ satisfying for any $t > 0$,
		\begin{align}\label{1.6}
			&\quad\sup_{0\leq t'\leq t}\Big(\|u(t')\|^2_{H^{2}({\mathbb{R}^2})}+\|b(t')\|^2_{H^{2}({\mathbb{R}^2})}+\|w(t')\|^2_{H^{2}({\mathbb{R}^2})}\Big)\nonumber \\
			&\ \ \ \ +\lambda\int_{0}^{t}\left(\|\nabla u(t')\|^2_{H^{2}({\mathbb{R}^2})}+\|w(t')\|^2_{H^2(\mathbb{R}^2)} \right) \, dt' +\int_{0}^{t} \|\partial_{1}b(t')\|^2_{H^{1}({\mathbb{R}^2})}\, dt' \leq \epsilon.
		\end{align}
	\end{Theorem}

\begin{Remark}
The smallness assumption on the initial data is essential in the present work. We shall investigate the global well-posedness of the Cauchy problem \eqref{1.3} for a class of large initial data in future work.
\end{Remark}

\subsection{Strategy on the proof of Theorem \ref{th1.1}}
\ \ \ \\

We explain the main difficulties and strategies involved in the proof of Theorem \ref{th1.1}. The main difficulties stem from the absence of dissipation terms for $w,b$ and the strong nonlinear interactions arising among the velocity field, the micro-rotational velocity field, and the magnetic field. In general, solutions to transport equations without damping or dissipation grow in time and thereby destabilize the system \eqref{1.3}. The main purpose of this paper is to capture the enhanced dissipation from the nontrivial background magnetic field and the strong nonlinear coupling of the system \eqref{1.3}.

More precisely, the main difficulty in establishing estimates for the energy functional in \eqref{1.6} lies in effectively controlling the following term:
\begin{equation*}
\int^t_0 \int_{\Rt} \pa_1u_1|\pa^2_2 b_1|^2 \, dx \, dt'.
\end{equation*}
In Proposition \ref{pr3.1}, substituting $\partial_1u_1$ by $\partial_tb_{1} +u\cdot\nabla b_{1}-b\cdot\nabla u_{1}$ via the third equation in \eqref{1.3}, we obtain
\begin{align*}
&\int^t_0 \int_{\Rt} \pa_1u_1|\pa^2_2 b_1|^2 \, dx \, dt'\nonumber \\
&=-\int^t_0 \int_{\Rt} b_2\pa_2u_1|\pa^2_2 b_1|^2 \, dx \, dt'+some ``good" terms \nonumber \\
&\lesssim\underbrace{\left(\int^t_0 \int_{\Rt} \lvert b_2\rvert^2 \lvert\pa^2_2 b_1\rvert^2 \, dx \, dt' \right)^\frac{1}{2}}_{:=J}\underbrace{\left(\int^t_0 \int_{\Rt} \lvert\pa_2 u_1\rvert^2 \lvert\pa^2_2 b_1\rvert^2 \, dx \, dt' \right)^\frac{1}{2}}_{``good" term}+some ``good" terms.
\end{align*}
Next, we still need to control the term $J$. In our analysis, since our assumptions on the initial data do not involve negative-order Sobolev norms, the standard $L^{2}$ decay estimates cannot effectively control $\|b_{2}\|_{L_{t}^{2}L_{x}^{\infty}}$. In fact, the critical Sobolev embedding does not hold in $\mathbb{R}^{2}$. Consequently,
\begin{align*}
&\|b_{2}\|_{L^{\infty}}\nlesssim C\|b_{2}\|_{\dot{H}^{1}}=C\|\partial_{1}b\|_{L^{2}},\\
&\int^t_0 \int_{\Rt} \lvert b_2\rvert^2 \lvert\pa^2_2 b_1\rvert^2 \, dx \, dt' \nlesssim C\sup_{0\leq t'\leq t}\|b(t')\|^2_{H^2}\int^t_0\|\partial_{1}b\|_{L^{2}}^{2}\, dt'.
\end{align*}
To overcome the above difficulty, we treat these nonlinear terms as a unified structure and control them via the pseudo-negative-derivative technique (cf. \cite{Ding-Pan-Zhu}).

To this end, we first introduce the following partial Els\"{a}sser variables
\begin{align}\label{1.7}
		\psi_{\pm}:=  ~ u_2 \pm b_2.
	\end{align}
Owing to the mismatch between the viscosity coefficient and the magnetic diffusion coefficient in \eqref{1.7}, which yields estimation errors, we also introduce the following quantity to remedy such errors:
\begin{align}\label{1.8}
		\mathcal{H}_{\pm}:= ~ \lvert\psi_{\pm}\rvert^2 ~ \mp~ \pa_t \int_{-\infty}^{x_1} \lvert \psi_{\pm}\rvert^2 \, dx_1'.
	\end{align}
With the help of $\psi_{\pm}, \mathcal{H}_{\pm}$ in \eqref{1.7} and \eqref{1.8}, by integrating the favorable directions ($x_{1}$-direction) and considering \eqref{3.1}, we conclude that
       \begin{align*}
			\int^t_0 \int_{\Rt}  \left(\lvert\psi_{\pm}\rvert^2\mp \pa_t \int_{-\infty}^{x_1} \lvert\psi_\pm\rvert^2 \, dx_1'\right) \lvert\pa^2_2 b_1\rvert^2 \, dx \, dt'=...,
		\end{align*}
where $\int_{-\infty}^{x_1} \lvert\psi_\pm\rvert^2 \, dx_1'$ is the pseudo-negative-derivative term.

In Proposition \ref{pr3.2}, by virtue of $\psi_{\pm}, \mathcal{H}_{\pm}$, we are able to establish uniform estimates for the nonlinear term $J$.

Moreover, although the second equation in \eqref{1.3} contains no angular viscosity, we exploit the weak dissipative property inherent in the damping term $4\chi w$ to effectively establish estimates for the nonlinear terms involving $w$.

The rest of the paper is organized as follows. In Section \ref{se2}, we present some useful preliminary results that will be frequently used in the subsequent analysis. In Section \ref{se3}, we focus on establishing uniform a priori estimates for the energy functionals $E_{0}, E_{1}$ and $E_{a,\pm}$ associated with the system \eqref{1.3}.  In Section \ref{se4}, Combining the estimates obtained in Section \ref{se3} and the local well-posedness of solutions, we complete the proof of Theorem \ref{th1.1} via the bootstrapping argument.

	\section{\bf Preliminaries}\label{se2}
In this section, we introduce some definitions and several calculus inequalities that are used in the subsequent sections. To capture the desired dissipation of system \eqref{1.3} along the $x_{1}$-direction, we first define several energy functionals as follows:
\begin{equation}\label{2.1}
		\begin{aligned}
			E_0(t):=&\sup_{0\leq t'\leq t}\left(\|u(\cdot,t')\|^2_{H^2}+\|w(\cdot,t')\|^2_{H^2}+\|b(\cdot,t')\|^2_{H^2} \right)\\
			&~+\lambda \int_{0}^{t} \left(\|\nabla u(\cdot,t')\|^2_{H^2}+\|w(\cdot,t')\|^2_{H^2}\right) \, dt' ,\\
			E_1(t):=&\int_{0}^{t} \|\partial_1 b(\cdot,t')\|^2_{H^1} \, dt',\\
			E_{a,\pm}(t):=&\int^t_0 \int_{\Rt} \lvert\psi_{\pm}\rvert^2\lvert\pa^2_2 b_1\rvert^2 \, dx \, dt'.
		\end{aligned}
	\end{equation}
Then the total energy of system \eqref{1.3} is defined by:
\begin{equation}\label{2.2}
E_{total}(t):=E_0(t)+E_1(t)+E_{a,+}(t)+E_{a,-}(t).
\end{equation}

 We first state the general \emph{Gagliardo-Nirenberg-Sobolev} inequality on the whole space $\mathbb{R}^2$.
	\begin{Lemma}\label{le2.1}
		Let $2\leq p\leq \infty$ and $0\leq \alpha\leq j < m$; when $p=\infty$, we further require $\alpha\leq j+1$ and $m\geq j+2$. Then for any $f\in C^{\infty}_{0}(\mathbb{R}^2)$, we have
		\begin{equation}\label{2.3}
			\|\nabla^{j}f\|_{L^p}\lesssim \|\nabla^{m}f\|_{L^2}^{\theta}\|\na^{\alpha}f\|_{L^2}^{1-\theta},
		\end{equation}
		where $0\leq\theta\leq1$ and $j$ satisfy
		\begin{equation*}
			\frac{j}{2}-\frac{n}{p}=\theta(\frac{m}{2}-\frac{1}{2})+(1-\theta)(\frac{\alpha}{2}-\frac{1}{2}).
		\end{equation*}
	\end{Lemma}
	
	\begin{proof}
		See Lemma A.1. in \cite{Guo-Wang2012}.
	\end{proof}
	\begin{Lemma}\label{le2.2}
		For two real valued functions $f,g\in H^s(\mathbb{R}^2)$, and for any multi-index $|\alpha|\leq s$, the following inequality holds when the right hand side is bounded.
		\begin{equation}\label{2.4}
			\|\na^\al(fg)\|_{L^2}\lesssim \|f\|_{L^\infty}\|\na^s g\|_{L^2}+\|g\|_{L^\infty}\|\na^s f\|_{L^2}.
		\end{equation}
	\end{Lemma}
	\begin{proof}
		The proof of this estimate can be consulted in \cite{Kato-Ponce1988}.
	\end{proof}
	\begin{Lemma}\label{le2.3}
		Assume that $s>0$, $f,g\in H^s(\mathbb{R}^2)\cap L^\infty(\mathbb{R}^2)$, define the commutator
		$$[\partial^s,f\cdot\nabla]g=\partial^s(f\cdot\nabla g)-f\cdot\nabla\partial^s g.$$
		Then there exists a constant $C$ such that
		\begin{equation}\label{2.4}
			\|[\partial^s,f\cdot\nabla]g\|_{L^{2}}\lesssim \|\nabla f\|_{L^{\infty}}\|\partial^s g\|_{L^{2}}+\|\partial^s f\|_{L^{2}}\|\nabla g\|_{L^{\infty}}.
		\end{equation}
		\begin{proof}
		The proof of this estimate can be consulted in \cite{Kato-Ponce1988}.
		\end{proof}
	\end{Lemma}
	\begin{Lemma}\label{le2.4}
		Let $f,g\in H^1(\mathbb{R}^2)\cap L^{\infty}(\mathbb{R}^2)$, then there exists a constant $C$ such that
		\begin{equation}\label{2.4}
			\|f\|_{L^\infty_{x_i}} \leq C\|f\|^{\frac{1}{2}}_{L^2_{x_i}} \|\pa_i f\|^{\frac{1}{2}}_{L^2_{x_i}},
		\end{equation}
		as well as
		\begin{equation}\label{2.5}
			\|f\pa_i g\|_{L^2}\leq C\|f\|_{L^2_{x_j}L^{\infty}_{x_i}}\|\pa_i g\|_{L^{\infty}_{x_j}L^2_{x_i}},
		\end{equation}
		for $i=1,2$ and $j\neq i$.
		\begin{proof}
			See Proposition 2.1 in \cite{Ding-Pan-Zhu}.
		\end{proof}
	\end{Lemma}
	\begin{Lemma}\label{le2.5}
		Let $f\in H^2(\Rt)\cap L^\infty(\Rt)$, then it holds that
		\begin{equation}\label{2.6}
			\|f\|_{L^\infty}\leq C\|f\|_{L^2}^\frac{1}{4}\|\pa_1f\|_{L^2}^\frac{1}{4}\|\pa_2f\|_{L^2}^\frac{1}{4}\|\pa_1\pa_2f\|_{L^2}^\frac{1}{4}
		\end{equation}
		for some constant $C$.
	\end{Lemma}
	\begin{proof}
			See Lemma 2.2 in \cite{Lin2020}.
		\end{proof}

	\section{\bf A priori estimates}\label{se3}
	\indent In this section, we first establish two core propositions, which are essential for estimating the energy functionals $E_{a,\pm}$, $E_0$ and $E_1$ defined in \eqref{2.1}. Subsequently, using the core estimates of Propositions \ref{pr3.1} and \ref{pr3.2}, we further derive uniform estimates for the energy functionals $E_{a,\pm}$, $E_0$ and $E_1$.\\

	We now proceed to the proof of Propositions \ref{pr3.1} and \ref{pr3.2}.
	\begin{Proposition}\label{pr3.1}
		Let $E_{a,\pm}$, $E_0$ and $E_1$ be given by \eqref{2.1} and $\psi_{\pm},\mathcal{H}_{\pm}$ as defined in \eqref{1.7} and \eqref{1.8}, then the following holds
		\begin{align*}
			\int^t_0 \int_{\Rt} \mathcal{H}_{\pm}\lvert\pa^2_2 b_1\rvert^2 \, dx \, dt' &=\int^t_0 \int_{\Rt} \left(\lvert\psi_{\pm}\rvert^2\mp \pa_t \int^{x_1}_{-\infty}\lvert\psi_{\pm}\rvert^2 \, dx_1'\right) \lvert\pa^2_2 b_1 \rvert^2 \, dx \, dt' \\
			&\leq C (E_0+ E_0^\frac{3}{2})(E_0 +E_1) + C E_0^\frac{1}{2} E_{a,\pm} +C E_0 E_{a,\pm}^\frac{1}{2}.
		\end{align*}
	\end{Proposition}
	\begin{proof}
		Making use of the property of $\psi_{\pm}$, taking the second components of equations \eqref{1.3}$_1$ and \eqref{1.3}$_3$, we deduce that
		\begin{align*}
			\pa_1 \psi_{\pm} \mp \pa_t\psi_{\pm}= \pm u\cdot\na\psi_{\pm}- b\cdot\na\psi_{\pm} \mp (\mu+\chi)\Delta u_2 \pm \pa_2 p \mp 2\chi \pa_1 w.\tag{3.1}\label{3.1}
		\end{align*}
		For the equation \eqref{3.1}, multiplying it with $2\psi_{\pm}$ and integrating over $(-\infty,x_1]$, one has that
		\begin{align*}
			\mathcal{H}_{\pm}&=\lvert\psi_{\pm}\rvert^2\mp \pa_t \int^{x_1}_{-\infty}\lvert\psi_{\pm}\rvert^2 \, dx_1' \\
			&=~2 \int^{x_1}_{-\infty}\left(\pm u\cdot\na\psi_{\pm}- b\cdot\na\psi_{\pm} \mp (\mu+\chi)\Delta u_2 \pm \pa_2p \mp 2\chi \pa_1 w\right)\psi_{\pm} \, dx_1'.\tag{3.2}\label{3.2}
		\end{align*}
		Next, we take the $L^2$ inner product of \eqref{3.2} with $\lvert\pa^2_2b_1\rvert^2$ and integrate in time over $[0,t]$. Then we have
		\begin{align*}
			\int^t_0 \int_{\Rt}  \left(\lvert\psi_{\pm}\rvert^2\mp \pa_t \int_{-\infty}^{x_1} \lvert\psi_\pm\rvert^2 \, dx_1'\right) \lvert\pa^2_2 b_1\rvert^2 \, dx \, dt'=\sum_{k=1}^{4} J^{\pm}_{k},\tag{3.3}\label{3.3}
		\end{align*}
		where
		\begin{align*}
			J^{\pm}_1&=\pm2\int^t_0 \int_{\Rt} \left(\int_{-\infty}^{x_1}(u\cdot\na\psi_{\pm}\mp b\cdot\na\psi_{\pm})\psi_{\pm} \, dx_1'\right)\lvert\pa^2_2 b_1\rvert^2 \, dx \, dt',\\
			J^{\pm}_2&=\mp2(\mu+\chi)\int_0^t \int_{\Rt} \left(\int_{-\infty}^{x_1}\Delta u_2 \psi_{\pm} \, dx_1'\right)\lvert\pa^2_2 b_1\rvert^2 \, dx \, dt',\\
			J^{\pm}_3&=\pm2\int_0^t \int_{\Rt} \left(\int_{-\infty}^{x_1}\pa_2 p \psi_{\pm} \, dx_1'\right)\lvert\pa^2_2 b_1\rvert^2 \, dx \, dt',\\
			J^{\pm}_4&=\mp4\chi\int_0^t \int_{\Rt} \left(\int_{-\infty}^{x_1}\pa_1w \psi_{\pm} \, dx_1'\right)\lvert\pa^2_2 b_1\rvert^2 \, dx \, dt'.
		\end{align*}
		For the first term $J^{\pm}_1$, by integration by parts, it can be split into three parts as follows
		\begin{align*}
			J^{\pm}_1=&\pm2\int_0^t \int_{\Rt} \left(\int_{-\infty}^{x_1}( u_2\mp b_2)\pa_2\psi_{\pm}\psi_{\pm} \, dx_1'\right)\lvert\pa^2_2 b_1\rvert^2 \, dx \, dt'\\
			&\mp\int_0^t \int_{\Rt} ( u_1\mp b_1)\lvert\psi_{\pm}\rvert^2\lvert\pa^2_2 b_1\rvert^2 \, dx \, dt'\\
			&\pm\int_0^t \int_{\Rt} \left(\int_{-\infty}^{x_1}\pa_1    (u_1\mp b_1)\lvert\psi_{\pm} \rvert^2 \, dx_1'\right)\lvert\pa^2_2 b_1\rvert^2 \, dx \, dt'.
		\end{align*}
		Using H\"{o}lder's inequality, one infers that
		\begin{align*}
			J^{\pm}_1\leq& ~C\int^t_0 \left\|\int_{-\infty}^{x_1}(u_2\mp b_2)\pa_2\psi_{\pm}\psi_{\pm} \, dx_1'\right\|_{L^\infty}\|\pa^2_2 b_1\|^2_{L^2} \, dt'\\
			&+C \int^t_0 \|u_1\mp b_1\|_{L^\infty}\left(\int_{\Rt} \lvert\psi_{\pm}\rvert^2 \lvert\pa^2_2 b_1\rvert^2 \, dx \right)\, dt'\\
			&+C \int^t_0 \left\|\int^{x_1}_{-\infty} \pa_1(u_1\mp b_1)\lvert\psi_{\pm}\rvert^2 \, dx_1'\right\|_{L^\infty}\|\pa^2_2 b_1\|^2_{L^2} \, dt'\\
			:=&J^{\pm}_{1,1}+J^{\pm}_{1,2}+J^{\pm}_{1,3}.
		\end{align*}
		By Lemma \ref{le2.1} and Lemma \ref{le2.4}, the nonlinear terms in $J^{\pm}_{1,1}$ and $J^{\pm}_{1,3}$ can be controlled, and thus we deduce that
		\begin{align*}
			J^{\pm}_{1,1}&\lesssim \sup_{0\leq t'\leq t} \|\pa^2_2 b_1\|^2_{L^2} \int^t_0 \|u_2\mp b_2\|_{L^\infty}\|\pa_2\psi_{\pm}\|_{L^{\infty}_{x_2}L^2_{x_1}}\|\psi_{\pm}\|_{L^{\infty}_{x_2}L^{2}_{x_1}} \, dt'\\
			&\lesssim \sup_{0\leq t'\leq t}\|\pa^2_2 b_1\|^2_{L^2}\|u_2\mp b_2\|^\frac{1}{2}_{L^2}\|\psi_{\pm}\|^\frac{1}{2}_{L^2}\int_0^t \|\na^2(u_2\mp b_2)\|^{\frac{1}{2}}_{L^2}\|\pa^2_2\psi_{\pm}\|^\frac{1}{2}_{L^2}\|\pa_2\psi_{\pm}\|_{L^2} \, dt',
		\end{align*}
		and
		\begin{align*}
			J^{\pm}_{1,3}&\lesssim \sup_{0\leq t'\leq t} \|\pa^2_2 b_1\|^2_{L^2} \int^t_0 \|\psi_{\pm}\|_{L^\infty}\|\pa_1(u_1\mp b_1)\|_{L^\infty_{x_2}L^2_{x_1}}\|\psi_{\pm}\|_{L^{\infty}_{x_2}L^{2}_{x_1}} \, dt'\\
			&\lesssim \sup_{0\leq t'\leq t} \|\pa^2_2 b_1\|^2_{L^2}\|\psi_{\pm}\|_{L^2}\int^t_0 \|\na^2\psi_{\pm}\|^\frac{1}{2}_{L^2}\|\pa_2\psi_{\pm}\|^\frac{1}{2}_{L^2}\|\pa_1(u_1\mp b_1)\|^\frac{1}{2}_{L^2}\|\pa_2\pa_1(u_1\mp b_1)\|^\frac{1}{2}_{L^2} \, dt'.
		\end{align*}
		Using  the divergence-free condition $\pa_1b_1=-\pa_2b_2$ and Young's inequality, we deduce that
		\begin{align*}
			J_{1,1}^{\pm} &\lesssim \sup_{0\leq t'\leq t}\|b\|^2_{H^2}(\|u\|_{H^2}+\|b\|_{H^2})\int^t_0 \left(\|\na u\|^2_{H^2}+\|\pa_1b\|^2_{H^1}\right) \, dt'\\
			&\leq CE_0^\frac{3}{2}(E_0+E_1),\tag{3.4}\label{3.4}
		\end{align*}
		and
		\begin{align*}
			J^{\pm}_{1,3}&\lesssim \sup_{0\leq t'\leq t}\|b\|^2_{H^2}(\|u\|_{H^2}+\|b\|_{H^2})\int^t_0 \left(\|\na u\|^2_{H^2}+\|\pa_1b\|^2_{H^1}\right) \, dt'\\
			&\leq CE_0^\frac{3}{2}(E_0 +E_1 ).\tag{3.5}\label{3.5}
		\end{align*}
		By the definition of $E_{a,\pm}(t)$ and the Sobolev imbedding theoerm, we have
		\begin{align*}
			J^{\pm}_{1,2}&\lesssim \sup_{0\leq t'\leq t}(\|u\|_{H^2}+\|b\|_{H^2})E_{a,\pm}\leq CE_0^\frac{1}{2}E_{a,\pm}.\tag{3.6}\label{3.6}
		\end{align*}
		Hence, from \eqref{3.4}-\eqref{3.6}, we shall obtain
		\begin{align*}
			J^{\pm}_1 \leq CE_0^\frac{1}{2}E_{a,\pm}+CE_0^\frac{3}{2}(E_0+E_1).\tag{3.7}\label{3.7}
		\end{align*}
		For the second term $J^{\pm}_2$, we first apply the divergence-free condition $\pa_1u_1=-\pa_2u_2$ and then proceed with integration by parts, which gives
		\begin{align*}
			J^{\pm}_2 =&\mp 2(\mu+\chi)\int^t_0 \int_{\Rt} \left(\int_{-\infty}^{x_1} (\pa^2_1 u_2 +\pa^2_2 u_2)\psi_{\pm} \, dx_1'\right)\lvert\pa^2_2 b_1\rvert^2 \, dx \, dt'\\
			=&\mp 2(\mu+\chi)\int^t_0 \int_{\Rt} \left(\int_{-\infty}^{x_1} \pa_1(\pa_1 u_2 -\pa_2 u_1)\psi_{\pm} \, dx_1'\right)\lvert\pa^2_2 b_1\rvert^2 \, dx \, dt'\\
			=&\mp 2(\mu+\chi)\int^t_0 \int_{\Rt} (\pa_1 u_2 -\pa_2 u_1)\psi_{\pm} \lvert\pa^2_2 b_1\rvert^2 \, dx \, dt'\\
			&\pm 2(\mu+\chi)\int^t_0 \int_{\Rt} \left(\int_{-\infty}^{x_1} (\pa_1 u_2 -\pa_2 u_1)\pa_1\psi_{\pm} \, dx_1'\right)\lvert\pa^2_2 b_1\rvert^2 \, dx \, dt'\\
			:=&~J^{\pm}_{2,1} +J^{\pm}_{2,2}.
		\end{align*}
		Using H\"{o}lder's inequality to $J^{\pm}_{2,1}$, we have
		\begin{align*}
			J^{\pm}_{2,1}&\lesssim \left(\int^t_0 \int_{\Rt} |\psi_{\pm}|^2|\pa^2_2 b_1|^2 \, dx \, dt' \right)^\frac{1}{2} \left(\int^t_0 \int_{\Rt} |\na u|^2|\pa^2_2 b_1|^2 \, dx \, dt' \right)^\frac{1}{2}\\
			&\lesssim \sup_{0\leq t'\leq t}\|b\|_{H^2}\left(\int^t_0 \|\na u\|^2_{H^2} \, dt' \right)^\frac{1}{2} E^\frac{1}{2}_{a,\pm} \leq CE_0 E_{a,\pm}^\frac{1}{2}.\tag{3.8}\label{3.8}
		\end{align*}
		Furthermore, applying an anisotropic-type inequality and Lemma \ref{le2.4} to $J^{\pm}_{2,2}$, we see that
		\begin{align*}
			J^{\pm}_{2,2}&\lesssim \int^t_0 \left\|\int^{x_1}_{-\infty }(\pa_1 u_2 -\pa_2 u_1)\pa_1\psi_{\pm} \, dx_1' \right\|_{L^\infty}\|\pa^2_2 b_1\|^2_{L^2} \, dt'\\
			&\lesssim \sup_{0\leq t'\leq t}\|b\|^2_{H^2} \int^t_0 \|\na u\|_{L^{\infty}_{x_2}L^2_{x_1}}\|\pa_1 \psi_{\pm}\|_{L^{\infty}_{x_2}L^2_{x_1}} \, dt'\\
			&\lesssim \sup_{0\leq t'\leq t}\|b\|^2_{H^2} \int^t_0 \|\na u\|^\frac{1}{2}_{L^2} \|\pa_2\na u\|^\frac{1}{2}_{L^2}\|\pa_1\psi_{\pm}\|^\frac{1}{2}_{L^2}\|\pa_2\pa_1\psi_{\pm}\|^\frac{1}{2}_{L^2} \, dt'.
		\end{align*}
		Utilizing Young's inequality and the divergence-free condition $\diver b=0$, one obtains that
		\begin{align*}
			J^{\pm}_{2,2}&\lesssim \sup_{0\leq t'\leq t}\|b\|^2_{H^2}\int^t_0 \|\na u\|_{H^2}(\|\na u\|_{H^2}+\|\pa_1 b\|_{H^1}) \, dt'\\
			&\leq CE_0(E_0 +E_1 ).\tag{3.9}\label{3.9}
		\end{align*}
		Therefore,
		\begin{align*}
			J^{\pm}_2 \leq CE_0 E_{a,\pm}^\frac{1}{2} +CE_0(E_0+E_1).\tag{3.10}\label{3.10}
		\end{align*}
		For the third term $J_3^{\pm}$, we first treat $\pa_2p$. By applying the operator $\diver$ to \eqref{1.3}$_1$, we easily deduce that
		\begin{align*}
			p&=(-\De)^{-1}\left[\diver (u\cdot\na u-b\cdot\na b)+2\chi\diver \na^{\perp}w\right]=(-\De)^{-1}\sum_{i,j=1}^{2}\pa_i\pa_j(u_iu_j-b_ib_j).
		\end{align*}
		Consequently, we deduce that
		\begin{align*}
			J^{\pm}_3=\pm2\int_0^t \int_{\Rt} \left(\int_{-\infty}^{x_1}\left[(-\De)^{-1}\sum_{i,j=1}^{2}\pa_2\pa_i\pa_j(u_iu_j-b_ib_j) \right]\psi_{\pm} \, dx_1'\right)\lvert\pa^2_2 b_1\rvert^2 \, dx \, dt'.
		\end{align*}
		Using H\"{o}lder's inequality repeatedly and invoking Lemma \ref{le2.4}, one can infer that
		\begin{equation*}
			\begin{aligned}
				J^{\pm}_3 \lesssim& \int^t_0 \left\|(-\De)^{-1}\sum_{i,j=1}^{2}\pa_2\pa_i\pa_j(u_iu_j-b_ib_j)\right\|_{L^{\infty}_{x_2}L^2_{x_1}}\|\psi_{\pm}\|_{L^{\infty}_{x_2}L^2_{x_1}}\|\pa^2_2 b_1\|^2_{L^2} \, dt'\\
				\lesssim& \sup_{0\leq t' \leq t}\|\pa^2_2 b_1\|^2_{L^2}\|\psi_{\pm}\|_{L^2}^\frac{1}{2} \int^t_0 \sum_{i,j=1,1;1,2;2,1} \left(\|u_i\pa_1u_j\|_{L^{\infty}_{x_2}L^2_{x_1}}+\|b_i\pa_1b_j\|_{L^{\infty}_{x_2}L^2_{x_1}}\right)\|\pa_2\psi_{\pm}\|_{L^2}^\frac{1}{2} \, dt'\\
				\lesssim &\sup_{0\leq t' \leq t}(\|u\|_{H^2}^\frac{1}{2}+\|b\|_{H^2}^\frac{1}{2})\|b\|^2_{H^2}\\
				&\cdot\int^t_0 \sum_{i,j=1,1;1,2;2,1} \Biggl(\|u_i\pa_1 u_j\|_{L^2}^\frac{1}{2}\|\pa_2(u_i\pa_1u_j)\|_{L^2 }^\frac{1}{2}+\|b_i\pa_1 b_j\|_{L^2}^\frac{1}{2}\|\pa_2(b_i\pa_1b_j)\|_{L^2 }^\frac{1}{2} \Biggr)\|\pa_2\psi_{\pm}\|_{L^2}^\frac{1}{2} \, dt'.
			\end{aligned}
		\end{equation*}
		Using \eqref{2.4} and \eqref{2.5}, the term $J^{\pm}_3$ can be bounded as follows:
		\begin{align*}
			J^{\pm}_3\lesssim& \sup_{0\leq t'\leq t}(\|u\|_{H^2}^\frac{1}{2}+\|b\|_{H^2}^\frac{1}{2})\|b\|^2_{H^2}\\
			&\cdot\int^t_0\Biggl[~\sum_{i,j=1,1;1,2;2,1}\left(\|u_i\|_{L^2_{x_2}L^{\infty}_{x_1}}^\frac{1}{2}\|\pa_1u_j\|_{L^{\infty}_{x_2}L^{2}_{x_1}}^\frac{1}{2}\left(\|\pa_2u_i\pa_1 u_j\|_{L^2}^\frac{1}{2}+\|u_i\pa_2\pa_1u_j\|_{L^2}^\frac{1}{2}\right)\right)\\
			& +\left(\|b_i\|_{L^2_{x_2}L^{\infty}_{x_1}}^\frac{1}{2}\|\pa_1b_j\|_{L^{\infty}_{x_2}L^{2}_{x_1}}^\frac{1}{2}\left(\|\pa_2b_i\pa_1 b_j\|_{L^2}^\frac{1}{2}+\|b_i\pa_2\pa_1b_j\|_{L^2}^\frac{1}{2}\right)\right)\Biggr]\\
            &\cdot\left(\|\pa_2u_2\|^\frac{1}{2}_{L^2}+\|\pa_1 b_1\|_{L^2}^\frac{1}{2}\right) \, dt'\\
			\lesssim& \sup_{0\leq t'\leq t}(\|u\|_{H^2}^\frac{1}{2}+\|b\|_{H^2}^\frac{1}{2})\|b\|^2_{H^2}\\
			&\cdot\int^t_0 \Biggl[~\sum_{i,j=1,1;1,2;2,1}\left(\|u_i\|_{L^2}^\frac{1}{4}\|\pa_1u_i\|_{L^2}^\frac{1}{4}\|\pa_1 u_j\|_{L^2}^\frac{1}{4}\|\pa_2\pa_1u_j\|_{L^2}^\frac{1}{4}\|\pa_2u_i\|_{L^4}^\frac{1}{2}\|\pa_1u_j\|_{L^4}^\frac{1}{2}\right)\\
            & +\left(\|u_i\|_{L^2}^\frac{1}{4}\|\pa_1u_i\|_{L^2}^\frac{1}{4}\|\pa_1 u_j\|_{L^2}^\frac{1}{4}\|\pa_2\pa_1u_j\|_{L^2}^\frac{1}{4}\|u_i\|_{L^2}^\frac{1}{8}\|\pa_1 u_i\|_{L^2}^\frac{1}{8}\|\pa_2 u_i\|_{L^2}^\frac{1}{8}\|\pa_1\pa_2u_i\|_{L^2}^\frac{1}{8}\|\pa_2\pa_1u_j\|_{L^2}^\frac{1}{2}\right)\\
			& + \left(\|b_i\|_{L^2}^\frac{1}{4}\|\pa_1b_i\|_{L^2}^\frac{1}{4}\|\pa_1 b_j\|_{L^2}^\frac{1}{4}\|\pa_2\pa_1b_j\|_{L^2}^\frac{1}{4}\|\pa_2b_i\|_{L^2}^\frac{1}{4}\|\pa_1\pa_2 b_i\|_{L^2}^\frac{1}{4}\|\pa_1b_j\|_{L^2}^\frac{1}{4}\|\pa_1\pa_2b_j\|_{L^2}^\frac{1}{4}\right)\\
            & +\left(\|b_i\|_{L^2}^\frac{1}{4}\|\pa_1b_i\|_{L^2}^\frac{1}{4}\|\pa_1 b_j\|_{L^2}^\frac{1}{4}\|\pa_2\pa_1b_j\|_{L^2}^\frac{1}{4}\|b_i\|_{L^2}^\frac{1}{8}\|\pa_1 b_i\|_{L^2}^\frac{1}{8}\|\pa_2 b_i\|_{L^2}^\frac{1}{8}\|\pa_1\pa_2b_i\|_{L^2}^\frac{1}{8}\|\pa_2\pa_1b_j\|_{L^2}^\frac{1}{2}\right) \Biggr]\\
			& \cdot \left(\|\pa_2u_2\|^\frac{1}{2}_{L^2}+\|\pa_1 b\|_{H^1}^\frac{1}{2}\right) \, dt'\\
			\lesssim& \sup_{0\leq t'\leq t}(\|u\|_{H^2}^\frac{1}{2}+\|b\|_{H^2}^\frac{1}{2})\|b\|^2_{H^2}\\
			&\cdot \int^t_0 \left(\|\na u\|_{H^2}^\frac{3}{2}\|u\|_{H^2}^\frac{1}{2}+\|\pa_1 b\|_{H^1}^\frac{3}{2}\|b\|_{H^2}^\frac{1}{2}\right)\left(\|\na u\|^\frac{1}{2}_{H^2}+\|\pa_1 b\|_{H^1}^\frac{1}{2}\right) \, dt'.
		\end{align*}
		Making use of Young's inequality, we conclude that
		\begin{align*}
			J^{\pm}_3 &\lesssim \sup_{0\leq t'\leq t}(\|u\|_{H^2}+\|b\|_{H^2})\|b\|^2_{H^2}\int^t_0 \|\na u\|^2_{H^2}+\|\pa_1 b\|^2_{H^1} \, dt'\\
			&\leq CE_0^\frac{3}{2}(E_0+E_1).\tag{3.11}\label{3.11}
		\end{align*}
		For the last term $J^{\pm}_4$, by integration by parts, it can be represented as
		\begin{align*}
			J^{\pm}_4=\mp 4\chi \int^t_0 \int_{\Rt} w\psi_{\pm}\lvert\pa^2_2 b_1\rvert^2 \, dx \, dt' \pm 4\chi\int^t_0 \int_{\Rt} \left(\int^{x_1}_{-\infty}w\pa_1\psi_{\pm} \, dx_1'\right) \lvert\pa_2^2b_1\rvert^2 \, dx \, dt'.
		\end{align*}
		Combining H\"{o}lder's inequality with Lemma \ref{le2.4}, we arrive at
		\begin{align*}
			J_4^{\pm}\lesssim& \left(\int^t_0 \int_{\Rt}w^2\lvert\pa^2_2 b_1|^2 \, dx \, dt'\right)^\frac{1}{2}\left(\int^t_0 \int_{\Rt}\lvert\psi_{\pm}\rvert^2 \lvert\pa^2_2 b_1\rvert^2 \, dx \, dt' \right)^\frac{1}{2} \\
			&+\int^t_0 \left\|\int^{x_1}_{-\infty} w\pa_1\psi_{\pm} \, dx_1'\right\|_{L^\infty}\|\pa^2_1 b_2\|^2_{L^2} \, dt' \\
			\lesssim& \sup_{0\leq t'\leq t} \|b\|_{H^2}\left(\int^t_0 \|w\|^2_{H^2} \, dt' \right)^\frac{1}{2}\left(\int^t_0 \int_{\Rt}\lvert\psi_{\pm}\rvert^2 \lvert\pa^2_2 b_1\rvert^2 \, dx \, dt' \right)^\frac{1}{2}\\
			&+\sup_{0\leq t'\leq t}\|b\|^2_{H^2} \int^t_0 \|w\|_{L^\infty_{x_2}L^2_{x_1}}\|\pa_1 \psi_{\pm}\|_{L^\infty_{x_2}L^2_{x_1}} \, dt'\\
			\leq&~ C E_0 E_{a,\pm}^\frac{1}{2} +C\sup_{0\leq t'\leq t}\|b\|^2_{H^2}\int^t_0 \|w\|_{L^2}^\frac{1}{2}\|\pa_2w\|_{L^2}^\frac{1}{2}\|\pa_1\psi_{\pm}\|_{L^2}^\frac{1}{2}\|\pa_1\pa_2\psi_{\pm}\|_{L^2}^\frac{1}{2} \, dt'\\
			\leq&~ CE_0 E_{a,\pm}^\frac{1}{2}+ C\sup_{0\leq   t' \leq t}\|b\|^2_{H^2}\int^t_0 \|w\|_{H^2}\Big(\|\na u\|_{H^2}+\|\pa_1 b\|_{H^1}\Big) \, dt'.
		\end{align*}
		Finally, using Young's inequality, it is easy to see that
		\begin{align*}
			J^{\pm}_4 \leq CE_0 E_{a,\pm}^\frac{1}{2} +C E_0 (E_0+E_1).\tag{3.12}\label{3.12}
		\end{align*}
		In summary, substituting \eqref{3.7}, \eqref{3.10}, \eqref{3.11} and \eqref{3.12} into \eqref{3.3}, we then complete the proof of Proposition \ref{pr3.1}.\\
	\end{proof}
	\indent Next, we prove Proposition \ref{pr3.2}, which plays a key role in our energy estimates for $E_0(t)$.
	\begin{Proposition}\label{pr3.2}
		Let $E_{a,\pm}$, $E_0$ and $E_1$ be given by \eqref{2.1}, then the following holds
		\begin{align*}
			\int^t_0 \int_{\Rt} \pa_1u_1|\pa^2_2 b_1|^2 \, dx \, dt'\leq CE_0(E_{a,+}+E_{a,-})^\frac{1}{2}+C(E_0^\frac{1}{2}+E_0 +E_0^\frac{3}{2})(E_0+E_1).
		\end{align*}
	\end{Proposition}
	\begin{proof}
		Considering the third equation of \eqref{1.3} and taking the $L^2$ inner product with $|\pa^2_2 b_1|^2$, we deduce that
		\begin{align*}
			\int_{\Rt} \pa_1u_1\lvert\pa^2_2 b_1\rvert^2 \, dx &= \int_{\Rt} \left(\pa_t b_1 +u\cdot\na b_1 -b\cdot\na u_1 \right)\lvert\pa^2_2 b_1\rvert^2 \, dx :=\sum_{i=1}^3 M_i,\tag{3.13}\label{3.13}
		\end{align*}
		where
		\begin{align*}
			M_1&=-\int_{\Rt}b_2\pa_2u_1\lvert\pa^2_2 b_1\rvert^2 \, dx,\\
			M_2&=-\int_{\Rt} b_1\pa_1u_1\lvert\pa^2_2 b_1\rvert^2 \, dx,\\
			M_3&=\int_{\Rt} \left( \pa_t b_1 +u\cdot\na b_1\right)\lvert\pa^2_2 b_1\rvert^2 \, dx.
		\end{align*}
		For the term $M_1$, according to the definition of $\psi_{\pm}$, we have $b_2=\frac{\psi_{+}-\psi_{-}}{2}$. Thus, by H\"{o}lder's inequality, one obtains
		\begin{align*}
			\int^t_0 M_1 \, dt' &\lesssim \left(\int^t_0 \int_{\Rt} \lvert b_2\rvert^2 \lvert\pa^2_2 b_1\rvert^2 \, dx \, dt' \right)^\frac{1}{2} \left(\int^t_0 \int_{\Rt} \lvert\pa_2 u_1\rvert^2 \lvert\pa^2_2 b_1\rvert^2 \, dx \, dt' \right)^\frac{1}{2}\\
			&\lesssim \left(\int^t_0 \int_{\Rt}\left| \frac{\psi_{+}-\psi_{-}}{2}\right|^2 \lvert\pa^2_2 b_1\rvert^2 \, dx \, dt' \right)^\frac{1}{2} \left(\int^t_0  \|\pa_2 u_1\|^2_{L^\infty} \|\pa^2_2 b_1\|^2_{L^2} \, dt' \right)^\frac{1}{2} \\
			&\lesssim \sup_{0\leq t'\leq t}\|b\|_{H^2}\left(\int^t_0 \|\na u\|^2_{H^2} \, dt'\right)^\frac{1}{2} \left(\int^t_0 \int_{\Rt} \frac{\lvert\psi_{+}\rvert^2+\lvert\psi_{-}\rvert^2}{4} \lvert\pa^2_2 b_1\rvert^2 \, dx \, dt' \right)^\frac{1}{2}\\
			&\leq CE_0\left(E_{a,+}+E_{a,-}\right)^\frac{1}{2}.\tag{3.14}\label{3.14}
		\end{align*}
		For the second term $M_2$, it is easy to rewrite it as
		\begin{align*}
			M_2 &=\int_{\Rt} b_1 \lvert\pa^2_2 b_1\rvert^2 (b\cdot\na u_1) \, dx -\int_{\Rt} \left(\pa_t b_1 + u\cdot\na b_1\right) b_1\lvert\pa^2_2 b_1\rvert^2 \, dx\\
			&:= M_{2,1}+M_{2,2}.
		\end{align*}
		Invoking Lemma \ref{le2.5} on $M_{2,1}$, we can get
		\begin{align*}
			M_{2,1}&\lesssim \left(\int_{\Rt} \lvert b_1\rvert^2\lvert\pa^2_2 b_1 \rvert^2 \, dx \right)^\frac{1}{2}\left( \int_{\Rt} \lvert b\cdot\na u_1\rvert^2 \lvert\pa^2_2 b_1\rvert^2 \, dx \right)^\frac{1}{2} \\
			&\lesssim \|b\|^2_{L^\infty}\|\pa^2_2 b_1\|^2_{L^2}\|\na u\|_{L^\infty}\\
			&\lesssim \|b\|_{L^2}^\frac{1}{2}\|\pa_1 b\|_{L^2}^\frac{1}{2}\|\pa_2 b\|_{L^2}^\frac{1}{2}\|\pa_2\pa_1 b\|_{L^2}^\frac{1}{2} \|b\|^2_{H^2}\|\na u\|_{H^2}\\
			&\lesssim \|b\|^3_{H^2}\|\na u\|_{H^2}\|\pa_1 b\|_{H^1}.\tag{3.15}\label{3.15}
		\end{align*}
	Integrating \eqref{3.15} with respect to $t$, one obtains
		\begin{align*}
			\int^t_0 M_{2,1} \, dt' \lesssim \sup_{0\leq t'\leq t}\|b\|^3_{H^2} \int^t_0 \|\na u\|^2_{H^2}+\|\pa_1 b\|_{H^1}^2 \, dt' \leq CE_0^\frac{3}{2 }(E_0 +E_1).\tag{3.16}\label{3.16}
		\end{align*}
		By integration by parts and the commutator technique, we can represent $M_{2,2}$ as
		\begin{align*}
			M_{2,2}=&-\frac{1}{2} \frac{d}{dt}\int_{\Rt}\lvert b_1\rvert^2\lvert\pa_2^2b_1\rvert^2 \, dx + \frac{1}{2} \int_{\Rt}\lvert b_1\rvert^2 \frac{d}{dt}\lvert\pa_2^2b_1\rvert^2 -u\cdot\na\lvert b_1\rvert^2 \lvert\pa^2_2 b_1\rvert^2 \, dx\\
			=& -\frac{1}{2} \frac{d}{dt}\int_{\Rt}\lvert b_1\rvert^2\lvert\pa^2_2 b_1\rvert^2 \, dx +\int_{\Rt}\lvert b_1\rvert^2\pa^2_2 b_1\pa^2_2(\pa_1u_1+b\cdot\na u_1-u\cdot\na b_1) \, dx\\
			&-\frac{1}{2}\int_{\Rt} u\cdot\na\lvert b_1\rvert^2 \lvert\pa^2_2 b_1\rvert^2 \, dx\\
			=&-\frac{1}{2} \frac{d}{dt}\int_{\Rt}\lvert b_1\rvert^2\lvert\pa_2^2b_1\rvert^2 \, dx+\int_{\Rt}\lvert b_1\rvert^2\pa^2_2 b_1 \Bigg(\pa^2_2(\pa_1u_1+b\cdot\na u_1) -[\pa^2_2, u\cdot\na]b_1\Bigg) \, dx\\
			:=&-\frac{1}{2} \frac{d}{dt}\int_{\Rt}\lvert b_1\rvert^2\lvert\pa_2^2b_1\rvert^2 \, dx+M_{2,2,1}+M_{2,2,2}+M_{2,2,3}.
		\end{align*}
		For the second through fourth terms of the above equality, using H\"{o}lder's inequality, Lemma \ref{le2.2} and Lemma \ref{le2.5}, one deduces that
		\begin{align*}
			M_{2,2,1} =&\int_{\Rt} \lvert b_1\rvert^2\pa^2_2b_1\pa^2_2\pa_1u_1 \, dx\\
			\lesssim& ~\|b_1\|^2_{L^\infty}\|\pa^2_2 b_1\|_{L^2}\|\pa^2_2\pa_1 u_1\|_{L^2}\\
			\lesssim&~\|b\|_{L^2}^\frac{1}{2}\|\pa_1 b\|_{L^2}^\frac{1}{2}\|\pa_2 b\|_{L^2}^\frac{1}{2}\|\pa_2\pa_1 b\|_{L^2}^\frac{1}{2}\|b\|_{H^2}\|\na u\|_{H^2}\\
			\lesssim&~\|b\|^2_{H^2}\|\pa_1 b\|_{H^1}\|\na u\|_{H^2},
		\end{align*}
		and
		\begin{align*}
			M_{2,2,2}=&\int_{\Rt}\lvert b_1\rvert^2\pa^2_2 b_1\pa^2_2(b\cdot\na u_1) \, dx\\
			\lesssim&~ \|b_1\|^2_{L^\infty}\|\pa^2_2b_1\|_{L^2}\Big(\|\pa^2_2 b\|_{L^2}\|\na u_1\|_{L^\infty}+\|b\|_{L^\infty}\|\pa^2_2\na u_2\|_{L^2} \Big)\\
			\lesssim&~ \|b\|_{L^2}^\frac{1}{2}\|\pa_1 b\|_{L^2}^\frac{1}{2}\|\pa_2 b\|_{L^2}^\frac{1}{2}\|\pa_2\pa_1 b\|_{L^2}^\frac{1}{2}\|b\|^2_{H^2}\|\na u\|_{H^2}\\
			\lesssim&~ \|b\|^3_{H^2}\|\pa_1 b\|_{H^1}\|\na u\|_{H^2}.
		\end{align*}
		In addition, noting that $[\pa^2_2,u\cdot\na]b_1=\pa^2_2u\cdot\na b_1+2\pa_2u\cdot\na\pa_2 b_1$, then we also have
		\begin{align*}
			M_{2,2,3}=&-\int_{\Rt} \lvert b_1\rvert^2 \pa^2_2 b_1[\pa^2_2,u\cdot\na]b_1 \, dx\\
			\lesssim&~\|b_1\|^2_{L^\infty}\|\pa^2_2 b_1\|_{L^2}(\|\pa^2_2 u \cdot \na b_1\|_{L^2}+\|\pa_2 u\cdot\na\pa_2 b_1\|_{L^2})\\
			\lesssim&~\|b\|^2_{H^2}\|\pa_1 b\|_{H^1}(\|\pa^2_2 u\|_{L^3}\|\na b_1\|_{L^6}+\|\pa_2 u\|_{L^\infty}\|\na\pa_2 b_1\|_{L^2})\\
			\lesssim& ~\|b\|^3_{H^2}\|\pa_1 b\|_{H^1}\|\na u\|_{H^2}.
		\end{align*}
		From the above, we immediately deduce that
		\begin{align*}
			\int_{0}^{t} M_{2,2} \, dt' &\lesssim \int^t_0 \frac{d}{dt}\left(\int_{\Rt} \lvert b_1\rvert^2\lvert\pa^2_2 b_1\rvert^2 \, dx \right)\, dt' +\int^t_0 \left(\|b\|^2_{H^2}+\|b\|^3_{H^2}\right)\|\pa_1 b\|_{H^1}\|\na u\|_{H^2} \, dt'\\
			&\lesssim \sup_{0\leq t'\leq t}\|b\|^4_{H^2} +\sup_{0\leq t'\leq t}(\|b\|^2_{H^3}+\|b\|^3_{H^2})\int^t_0 \|\na u\|^2_{H^2}+\|\pa_1 b\|^2_{H^1} \, dt'\\
			&\leq C E_0^2 +C (E_0 +E_0^\frac{3}{2})(E_0+E_1).\tag{3.17}\label{3.17}
		\end{align*}
		Hence, it follows from \eqref{3.16} and \eqref{3.17} that
		\begin{align*}
			\int^t_0 M_2 \, dt' \leq C (E_0 +E_0^\frac{3}{2})(E_0+E_1).\tag{3.18}\label{3.18}
		\end{align*}
		Finally, we treat the last term $M_3$. By a method similar to the one used for $M_{2,2}$, we deduce that
		\begin{align*}
			M_3=&~\frac{d}{dt}\int_{\Rt}b_1\lvert\pa_2^2b_1\rvert^2 \, dx - \int_{\Rt}b_1 \frac{d}{dt}\lvert\pa_2^2b_1\rvert^2 -u\cdot\na b_1 \lvert\pa^2_2 b_1\rvert^2 \, dx\\
			=&~\frac{d}{dt}\int_{\Rt}b_1\lvert\pa_2^2b_1\rvert^2 \, dx +2\int_{\Rt} b_1\pa^2_2 b_1\pa^2_2(u\cdot\na b_1 -b\cdot\na u_1-\pa_1u_1) \, dx\\
			&~+\int_{\Rt} u\cdot\na b_1\lvert\pa^2_2 b_1\rvert^2 \, dx\\
			=&~\frac{d}{dt}\int_{\Rt}b_1\lvert\pa_2^2b_1\rvert^2 \, dx+2\int_{\Rt} b_1\pa^2_2 b_1(\pa^2_2u\cdot\na b_1+2\pa_2 u\cdot\na\pa_2b_1) \, dx\\
			&~-2\int_{\Rt} b_1\pa^2_2b_1 \pa^2_2(b\cdot\na u_1+\pa_1u_1) \, dx.
		\end{align*}
		Furthermore, using integration by parts and divergence free condition, $M_3$ can be decomposed into the following terms:
		\begin{align*}
			&\frac{d}{dt}\int_{\Rt}b_1\lvert\pa_2^2b_1\rvert^2 \, dx-6\int_{\Rt} b_1\pa^2_2 b_1\pa^2_2b_1\pa_1u_1 \, dx\\
			+&~\int_{\Rt} \bigg(2b_1\pa^2_2b_1\pa^2_2 u\cdot\na b_1+4b_1\pa^2_2b_1\pa_2u_1\pa_2\pa_1b_1
			-2b_1\pa^2_2 b_1\pa^2_2 b_2\pa_2u_1 \\-&4b_1\pa^2_2b_1\pa_2 b\cdot\na\pa_2u_1-2b_1\pa^2_2 b_1b\cdot\na\pa^2_2 u_1\bigg)\\
			+&~\bigg(2\pa_1b_1\pa^2_2b_1\pa_2^2u_1-2\pa_2b_1\pa_1\pa_2b_1\pa^2_2u_1-2b_1\pa_1\pa_2b_1\pa^3_2u_1\bigg) \, dx\\
			:=&~ M_{3,1}+M_{3,2}+M_{3,3}.
		\end{align*}
		From the estimation process of $M_{2}$, one readily finds that
		\begin{align*}
			\int^t_0 M_{3,1} \, dt' &\lesssim \sup_{0\leq t'\leq t}(\|b\|^3_{H^2}+\|b\|^4_{H^2}) +\sup_{0\leq t'\leq t} (\|b\|^2_{H^2}+\|b\|^3_{H^2})\int^t_0 \|\na u\|_{H^2}\|\pa_1 b\|_{H^1} \, dt'\\
			&\leq C(E_0^\frac{3}{2}+E_0^2)+C(E_0+E_0^\frac{3}{2})(E_0 +E_1).\tag{3.19}\label{3.19}
		\end{align*}
		Applying H\"{o}lde's and Young's inequality, Lemma \ref{le2.4} and Lemma \ref{le2.5}, it is straightforward to derive that
		\begin{align*}
			\int^t_0 M_{3,2} \, dt' &\lesssim \sup_{0\leq t'\leq t}\|b\|^2_{H^2}\int^t_0 \|\pa_1 b\|_{H^1}\|\na u\|_{H^2} \, dt' \\
			&\leq CE_0(E_0+E_1),\tag{3.20}\label{3.20}
		\end{align*}
		and
		\begin{align*}
			\int^t_0 M_{3,3} \, dt' &\lesssim \sup_{0\leq t'\leq t}\|b\|_{H^2}\int^t_0 \|\pa_1 b\|_{H^1}\|\na u\|_{H^2} \, dt'\\
			&\leq CE_0^\frac{1}{2}(E_0+E_1).\tag{3.21}\label{3.21}
		\end{align*}
		From the above results, we can obtain
		\begin{align*}
			\int^t_0 M_{3} \, dt' \leq C(E_0^\frac{1}{2}+E_0 +E_0^\frac{3}{2})(E_0+E_1).\tag{3.22}\label{3.22}
		\end{align*}
		Finally, combining \eqref{3.14},\eqref{3.18} with \eqref{3.22}, we immediately complete the proof of the Proposition \ref{pr3.2}.
	\end{proof}
	
	\indent In what follows, with the help of Propositions \ref{pr3.1} and \ref{pr3.2}, we focus on estimating $E_{a,\pm}$, $E_0$ and $E_{1}$ and we start from the estimation for $E_{a,\pm}$.
	\begin{Lemma}\label{le3.1}
		Let $E_{a,\pm}$, $E_0$ and $E_1$ be given by \eqref{2.1}, then the following holds
		\begin{align*}
			E_{a,\pm}(t)=\int^t_0 \int_{\Rt} \lvert\psi_{\pm}\rvert^2\lvert\pa^2_2 b_1\rvert^2 \,dx \, dt' \leq C (E_0+ E_0^\frac{3}{2})(E_0 +E_1) + C E_0^\frac{1}{2} E_{a,\pm} +C E_0 E_{a,\pm}^\frac{1}{2}.
		\end{align*}
	\end{Lemma}
	\begin{proof}
		At first, by the definition of $\mathcal{H}_{\pm}$, we can rewrite $E_{a,\pm}$ as
		\begin{align*}
			E_{a,\pm}=&\int^t_0 \int_{\Rt} \left(\lvert\psi_{\pm}\rvert^2\lvert\mp\frac{d}{dt}\int^{x_1}_{-\infty} \lvert\psi_{\pm}\rvert^2 \, dx_1' \right)\lvert\pa^2_2 b_1\rvert^2 \, dx \, dt'\\
			&\pm\int^t_0 \int_{\Rt} \left(\frac{d}{dt}\int^{x_1}_{-\infty} \lvert\psi_{\pm}\rvert^2 \, dx_1' \right)\lvert\pa^2_2 b_1\rvert^2 \,dx \, dt'\\
			:=&~G_1+G_2.
		\end{align*}
		For the term $G_1$, exploiting Proposition \ref{pr3.1},  we have
		\begin{align*}
			G_1 \leq C (E_0+ E_0^\frac{3}{2})(E_0 +E_1) + C E_0^\frac{1}{2} E_{a,\pm} +C E_0 E_{a,\pm}^\frac{1}{2}.\tag{3.23}\label{3.23}
		\end{align*}
		Using integration by parts, we deal with the term $G_2$ as follows:
		\begin{align*}
			G_2=&~\pm \int^t_0 \frac{d}{dt}\left(\int_{\Rt}\left(\lvert\pa^2_2 b_1\rvert^2\int^{x_1}_{-\infty}\lvert\psi_{\pm}\rvert^2 \, dx_1'\right) \, dx \right) \, dt'\\
			&~\mp 2\int^t_0 \int_{\Rt}\left(\int^{x_1}_{-\infty} \lvert\psi_{\pm}\rvert^2 \, dx_1'\right) \pa^2_2 b_1\pa^2_2 (\pa_1 u_1+b\cdot\na u_1 - u\cdot\na b_1 ) \, dx \, dt'.
		\end{align*}
		Invoking Lemma \ref{le2.4} and H\"{o}lder's inequality, we deduce that
		\begin{align*}
			G_2 \lesssim& \sup_{0\leq t'\leq t}\|\psi_{\pm}\|^2_{L^\infty_{x_2}L^2_{x_1}}\|\pa^2_2 b_1\|^2_{L^2}\\
			&~+\int^t_0 \|\psi_{\pm}\|^2_{L^\infty_{x_2}L^2_{x_1}}\|\pa^2_2 b_1\|_{L^2}\Bigg(\|\pa^2_2\pa_1u_1\|_{L^2}+\|\pa^2_2b\|_{L^2}\|\na u_1\|_{L^\infty}\\&
			~+\|b\|_{L^\infty}\|\pa^2_2\na u_1\|_{L^2}+\|\pa^2_2 u\|_{L^3}\|\na b_1\|_{L^6}+\|\pa_2 u\|_{L^\infty}\|\pa_2\na b_1\|_{L^2} \Bigg) \, dt'\\
			&~\mp \int^t_0 \int_{\Rt} \left(\int^{x_1}_{-\infty} |\psi_{\pm}|^2 \, dx_1' \right) \pa^2_2 b_1 (u\cdot\na \pa^2_2 b_1) \, dx \, dt'\\
			\lesssim& \sup_{0\leq t'\leq t}(\|u\|^2_{H^2}+\|b\|^2_{H^2})\|b\|^2_{H^2} \\&
			~+\sup_{0\leq t'\leq t}(\|u\|_{H^2}+\|b\|_{H^2})\|b\|_{H^2}\int^t_0 (\|\na u \|_{H^2}+\|\pa_2 b\|_{H^2})\|\na u\|_{H^2} \, dt'\\
			&~+\sup_{0\leq t'\leq t}(\|u\|_{H^2}+\|b\|_{H^2})\|b\|^2_{H^2}\int^t_0 (\|\na u \|_{H^2}+\|\pa_2 b\|_{H^2})\|\na u\|_{H^2} \, dt'\\
			&~\mp \int^t_0 \int_{\Rt} \left(\int^{x_1}_{-\infty} |\psi_{\pm}|^2 \, dx_1' \right) \pa^2_2 b_1 (u\cdot\na\pa^2_2 b_1) \, dx \, dt'.
		\end{align*}
		Next, using the divergence free condition $\pa_1u_1+\pa_2u_2=0$, it follows that
		\begin{align*}
			G_2 \leq&~ CE_0^2 +C(E_0+E_0^\frac{3}{2})(E_0+E_1) \\
			&~\pm \int^t_0 \int_{\Rt} u_2\left(\int^{x_1}_{-\infty} \pa_2 \psi_{\pm}\psi_{\pm} \, dx_1' \right)\lvert\pa^2_2 b_1\rvert^2 \, dx \, dt'\\
			&~\pm \frac{1}{2}\int^t_0 \int_{\Rt} u_1 \lvert\psi_{\pm}\rvert^2\lvert\pa^2_2 b_1\rvert^2 \, dx \, dt'.
		\end{align*}
		Applying an argument similar to that employed before, we deduce that
		\begin{align*}
			G_2 \leq&~ CE_0^2 +C(E_0+E_0^\frac{3}{2})(E_0+E_1)\\
			&+ \underbrace{C\int^t_0\|u_2\|_{L^\infty}\|\psi_{\pm}\|_{L^2}^\frac{1}{2}\|\pa_2\psi_{\pm}\|_{L^2}\|\pa^2_2 \psi_{\pm}\|_{L^2}^\frac{1}{2}\|\pa^2_2 b_1\|^2_{L^2} \, dt'}_{:=~\widetilde{G}}\\
			&+ C\sup_{0\leq t'\leq t} \|u_1\|_{L^\infty}\int^t_0 \int_{\Rt}\lvert\psi_{\pm}\rvert^2 \lvert\pa^2_2 b_1\lvert^2 \, dx \, dt'\\
			\leq& ~CE_0^2 +C(E_0+E_0^\frac{3}{2})(E_0+E_1)+CE_0^\frac{1}{2}E_{a,\pm}+ \widetilde{G}.\tag{3.24}\label{3.24}
		\end{align*}
		For the term $\widetilde{G}$, Young's inequality and Sobolev embedding theorem imply that
		\begin{align*}
			\widetilde{G} &\lesssim \int^t_0 \|u\|_{L^\infty}\|b\|_{H^2}^2\left(\|u\|^\frac{1}{2}_{L^2}+\|b\|^\frac{1}{2}_{L^2}\right) \left( \|\na u\|_{H^2}^\frac{3}{2}+\|\pa_1 b\|_{H^1}^\frac{3}{2} \right) \, dt'\\
			&\lesssim \sup_{0\leq t'\leq t}\left(\|u\|_{H^2}\|b\|^2_{H^2}+\|u\|_{H^2}^\frac{1}{2}\|b\|_{H^2}^\frac{5}{2}\right)\int^t_0 \|\na u\|^2_{H^2} +\|\pa_1 b\|^2_{H^1} \, dt'\\
			&\leq CE_0^\frac{5}{2} +CE_0^\frac{3}{2} (E_0+E_1).\tag{3.25}\label{3.25}
		\end{align*}
		From \eqref{3.23}-\eqref{3.25}, it is easy to get the result of Lemma \ref{le3.1} and we then complete this proof.
		\\
	\end{proof}
	Next, we carry out the estimation of $E_0$.
	\begin{Lemma}\label{le3.2}
		Let $E_{a,\pm}$, $E_0$ and $E_1$ be given by \eqref{2.1}, $\lambda=\min\{\mu,\frac{8\mu\chi}{\mu+2\chi}\}$, then the following holds
		\begin{align*}
			E_0(t)=&\sup_{0\leq t'\leq t}\left(\|u(\cdot,t')\|^2_{H^2}+\|w(\cdot,t')\|^2_{H^2}+\|b(\cdot,t')\|^2_{H^2} \right)\\
			&+\lambda \int_{0}^{t} \left(\|\nabla u(\cdot,t')\|^2_{H^2}+\|w(\cdot,t')\|^2_{H^2}\right) \, dt' \\
			\leq&~ C E_0(0)+CE_0E_1^\frac{1}{2}+CE_0(E_{a,+}+E_{a,-})^\frac{1}{2} +C(E_0^\frac{1}{2}+E_0+E_0^\frac{3}{2})(E_0+E_1).
		\end{align*}
	\end{Lemma}
	\begin{proof}
		According to the divergence free condition and Lemma \ref{le2.1}, for a function $g\in H^2(\mathbb{R}^2)$, by virtue of the equivalence of norms, it follows that
		\begin{gather*}
			\|g\|^2_{H^2}=\sum_{k=0}^{2}\|\nabla^{k}g\|^2_{L^2}\sim \|g\|^2_{L^2}+\sum_{i=1}^{2}\|\partial^{2}_{i}g\|^2_{L^2}.
		\end{gather*}
		Thus, we split the estimate of $E_0$ into two parts and use the above result.
		\paragraph{\bf Part \uppercase\expandafter{\romannumeral1}: $L^2$ Estimate}
		\ \ \ \\
		Taking the inner product of the first, second, and third equations of the system \eqref{1.3} with $u$, $w$ and $b$, respectively. Then we have
		\begin{align*}
			&\frac{1}{2}\frac{d}{dt}\left(\|u\|^2_{L^2}+\|w\|^2_{L^2}+\|b\|^2_{L^2}\right)+(\mu+\chi)\|\nabla u\|^2_{L^2}+4\chi\|w\|^2_{L^2}\\
			=&~-2\chi\int_{\mathbb{R}^2} \nabla^{\perp}w\cdot u \, dx +2\chi\int_{\mathbb{R}^2} (\cur u ) w \, dx
			:=\mathcal{N}_1+\mathcal{N}_2.
		\end{align*}
		For the terms $\mathcal{N}_1$ and $\mathcal{N}_2$, using H\"{o}lder's inequality and integration by parts, we shall obtain the following result
		\begin{align*}
			\mathcal{N}_1+\mathcal{N}_2 &=4\chi\int_{\mathbb{R}^2} \partial_1 u_2 w-\partial_2 u_1 w \, dx\\
			&=4\chi \int_{\Rt} (\cur u ) w \, dx\leq 4\chi  \|w\|_{L^2}\|\na u\|_{L^2}\\
			&\leq  \frac{\mu+2\chi}{2}\|\na u\|^2_{H^2}+\frac{8\chi^2}{\mu+2\chi}\|w\|^2_{H^2}.
		\end{align*}
		This shows that
		\begin{align*}
			\quad\frac{d}{dt}\left(\|u\|^2_{L^2}+\|w\|^2_{L^2}+\|b\|^2_{L^2}\right)+\mu\|\nabla u\|^2_{L^2}+\frac{8\mu\chi}{\mu+2\chi}\|w\|^2_{L^2}\leq 0.
		\end{align*}
		Thus,
		\begin{align*}
			&~\|u\|^2_{L^2}+\|w\|^2_{L^2}+\|b\|^2_{L^2}+\lambda\int^t_0 \left(\|\nabla u\|^2_{L^2}+\|w\|^2_{L^2} \right)\, dt'\\
			\leq& ~\|u_0\|^2_{L^2}+\|w_0\|^2_{L^2}+\|b_0\|^2_{L^2}
			\leq CE_0(0).\tag{3.26}\label{3.26}
		\end{align*}
		\paragraph{\bf Part \uppercase\expandafter{\romannumeral2}: Higher order estimate}
		\ \ \ \\
		Applying the derivative operator $\partial^2_{i}$ to \eqref{1.3}$_1$, \eqref{1.3}$_2$ and \eqref{1.3}$_3$, and then taking the $L^2$-inner product with $\partial^2_{i}u$, $\partial^2_{i}w$, $\partial^2_{i}b$, respectively, for $i=1,2$, we have
		\begin{align*}
			&\frac{1}{2}\frac{d}{dt}\sum_{i=1}^{2}(\|\partial^2_{i}u\|^2_{L^2}+\|\partial^2_{i}w\|^2_{L^2    }+\|\partial^2_{i}b\|^2_{L^2})\\
			+&~(\mu+\chi)\sum_{i=1}^{2}\|\partial^2_i\nabla u\|^2_{L^2}+4\chi\sum_{i=1}^{2}\|\partial^2_i w\|^2_{L^2}=\sum_{j=1}^{7}I_j,\tag{3.27}\label{3.27}
		\end{align*}
		where
		\begin{align*}
			I_1&=\sum_{i=1}^{2}\langle\partial^2_i \partial_2 b,\partial^2_iu\rangle+\sum_{i=1}^{2}\langle\partial^2_i\partial_2u,\partial^2_ib\rangle,\\
			I_2&=-2\chi\sum_{i=1}^{2}\langle\partial^2_i\nabla^{\perp}w,\partial^2_iu\rangle+2\chi\sum_{i=1}^{2}\langle\partial^2_i\cur u,\partial^2_i w\rangle,\\
			I_3&=-\sum_{i=1}^{2}\langle \pa^2_i(u\cdot\na u),\pa^2_iu\rangle,  \\
			I_4&=-\sum_{i=1}^{2}\langle \pa^2_i(u\cdot\na w),\pa^2_iw\rangle, \\
			I_5&=\sum_{i=1}^{2}\langle \pa^2_i(b\cdot\na b)-b\cdot\na \pa^2_ib,\pa^2_iu\rangle, \\
			I_6&=\sum_{i=1}^{2}\langle \pa^2_i(b\cdot\na u)-b\cdot\na \pa^2_iu,\pa^2_ib\rangle,\\
			I_7&=-\sum_{i=1}^{2}\langle \pa^2_i(u\cdot\na b),\pa^2_ib\rangle.
		\end{align*}
		By integration by parts, it follows trivially that
		\begin{align*}
			I_1&=\sum_{i=1}^{2}\int_{\Rt}\pa^2_i\pa_2b\cdot \pa^2_iu+ \pa^2_i\pa_2u\cdot \pa^2_ib\, dx\\
			&=\sum_{i=1}^{2}\int_{\Rt}\pa^2_i\pa_2b\cdot \pa^2_iu-\pa^2_iu\cdot \pa^2_i\pa_2b\, dx=0.\tag{3.28}\label{3.28}
		\end{align*}
		For the term $I_2$, combining H\"{o}lder's inequality and integration by parts, we arrive at
		\begin{align*}
			I_2&=2\chi\sum_{i=1}^{2}\int_{\Rt}\pa_i^2 w\cdot \pa^2_i \na^{\perp}u+\pa^2_i \cur u\cdot\pa^2_i w \, dx\\
			&\leq 4\chi\sum_{i=1}^2 \|\pa_i^2 w\|_{L^2}\|\pa^2_i\na u\|_{L^2}.
		\end{align*}
		Using Young's inequality, one obtains that
		\begin{align*}I_2\leq \frac{\mu+2\chi}{2}\sum_{i=1}^2\|\pa^2_i \na u\|^2_{L^2}+\frac{8\chi^2}{\mu+2\chi}\sum_{i=1}^2\|\pa^2_i w\|^2_{L^2}.
		\end{align*}
		Therefore, we arrive at
		\begin{align*}
			&\frac{d}{dt}\sum_{i=1}^{2}(\|\partial^2_{i}u\|^2_{L^2}+\|\partial^2_{i}w\|^2_{L^2    }+\|\partial^2_{i}b\|^2_{L^2})
			+\mu\sum_{i=1}^{2}\|\partial^2_i\nabla u\|^2_{L^2}+\frac{8\mu\chi}{\mu+2\chi}\sum_{i=1}^{2}\|\partial^2_i w\|^2_{L^2}\leq2\sum_{j=3}^{7}I_j.&\\
            \tag{3.29}\label{3.29}
		\end{align*}
		For the term $I_3$, together with Lemma \ref{le2.2}, H\"{o}lder's and Young's inequalities, we deduce that
		\begin{align*}
			I_3&\lesssim \sum_{i=1}^{2}\|\pa^2_i(u\cdot\na u)\|_{L^2}\|\pa^2_iu\|_{L^2}\\
			&\lesssim \sum_{i=1}^{2}\left(\|\pa^2_iu\|_{L^2}\|\na u\|_{L^\infty}+\|u\|_{L^\infty}\|\pa^2_i\na u\|_{L^2}\right)\|\pa^2_iu\|_{L^2}\\
			&\lesssim \|u\|_{H^2}\|\na u\|^2_{H^2}.
		\end{align*}
		Integrating $I_3$ with respect to $t$, one deduces that
		\begin{gather*}
			\int_0^t I_3 \, dt' \lesssim \sup_{0\leq t'\leq t}\|u\|_{H^2}\int^t_0 \|\na u\|^2_{H^2 } \, dt'\leq C E_0 ^{\frac{3}{2}}.\tag{3.30}\label{3.30}
		\end{gather*}
		For the fourth term $I_4$, noticing that $\langle u\cdot\na\pa^2_iw,\pa^2_i w\rangle=0$, it is obvious that
		\begin{align*}
			I_4&\lesssim\sum_{i=1}^{2}\left(\|\pa^2_iu\cdot\na w\|_{L^2}+\|\pa_iu\cdot\na\pa_iw\|_{L^2}\right)\|\pa^2_i w\|_{L^2}\\
			&\lesssim\sum_{i=1}^{2}\left(\|\pa^2_iu\|_{L^3}\|\na w\|_{L^6}+\|\pa_i u\|_{L^\infty}\|\pa_i\na w\|_{L^2}\right)\|\pa^2_iw\|_{L^2}\\
			&\lesssim \|\na u\|_{H^2}\|w\|^2_{H^2}\lesssim\|w\|_{H^2}(\|w\|^2_{H^2}+\|\na u\|^2_{H^2}).
		\end{align*}
		That is
		\begin{align*}
			\int^t_0 I_4 \, dt' \lesssim \sup_{0\leq t'\leq t}\|w\|_{H^2} \int^t_0(\|\na u\|^2_{H^2}+\|w\|^2_{H^2}) \, dt' \leq C E_0^{\frac{3}{2}}.\tag{3.31}\label{3.31}
		\end{align*}
		Now, we deal with the term $I_5$. First, we expand $I_5$ into the following form:
		\begin{align*}
			I_5=&\langle\pa^2_2 b\cdot\na b ,\pa^2_2 u \rangle +2\langle\pa_2b\cdot\na \pa_2 b,\pa^2_2u\rangle +\langle \pa^2_1(b\cdot\na b)-b\cdot\na\pa^2_1 b,\pa^2_1 u\rangle\\
			=&\langle\pa^2_2 b_1\pa_1b,\pa^2_2u\rangle+\langle\pa^2_2b_2\pa_2b,\pa^2_2u\rangle+2\langle\pa_2b_1\pa_1\pa_2b,\pa^2_2 u\rangle+2\langle\pa_2b_2\pa^2_2b,\pa^2_2u\rangle\\
			&+\langle\pa^2_1b\cdot\na b+2\pa_1b\cdot\na\pa_1b,\pa^2_1u\rangle.
		\end{align*}
		Noting that $\pa_1 b_1=-\pa_2 b_2$, we can rewrite $I_5$ as
		\begin{align*}
			I_5=&~\langle\pa^2_2 b_1\pa_1b,\pa^2_2u\rangle-\langle\pa_1\pa_2b_1\pa_2b,\pa^2_2u\rangle+2\langle\pa_2b_1\pa_1\pa_2b,\pa^2_2 u\rangle\\
            &-2\langle\pa_1b_1\pa_2^2b,\pa^2_2u\rangle
			+\langle\pa^2_1b\cdot\na b+2\pa_1b\cdot\na\pa_1b,\pa^2_1u\rangle.
		\end{align*}
		Furthermore, Lemma \ref{le2.1} and Lemma \ref{le2.4} imply that
		\begin{align*}
			I_5\lesssim&~\|\pa^2_2 b_1\|_{L^2}\|\pa_1b\|_{L^6}\|\pa^2_2u\|_{L^3}+\|\pa_1\pa_2b_1\|_{L^2}\|\pa_2b\|_{L^4}\|\pa^2_2 u\|_{L^4} \\
			&+\|\pa_1\pa_2 b\|_{L^2}\|\pa_2b_1\|_{L^4}\|\pa^2_2u\|_{L^4}+\|\pa^2_2b\|_{L^2}\|\pa_1 b_1\|_{L^6}\|\pa^2_2u\|_{L^3}\\
			&+\|\pa^2_1b\|_{L^2}\|\na b\|_{L^4}\|\pa^2_1u\|_{L^4}+\|\na\pa_1 b\|_{L^2}\|\pa_1 b\|_{L^6}\|\pa^2_1 u\|_{L^3}.
		\end{align*}
		It follows from the above results that
		\begin{align*}
			I_5\lesssim\|b\|_{H^2}\|\pa_1 b\|_{H^1}\|\na u\|_{H^2}.
		\end{align*}
		Integrating $I_5$ with respect to $t$, and using H\"{o}lder's inequality, one deduces that
		\begin{align*}
			\int_0^t I_5 \, dt' \lesssim \sup_{0\leq t'\leq t}\|b\|_{H^2}\left(\int^t_0 \|\na u\|^2_{H^2}\, dt'\right)^\frac{1}{2} \left(\int^t_0 \|\pa_1 b\|^2_{H^1} \, dt'\right)^\frac{1}{2}\leq C E_0 E_1^\frac{1}{2}.\tag{3.32}\label{3.32}
		\end{align*}
		For the term $I_6$, using an argument similar to the estimate of $I_5$, we obtain that
		\begin{align*}
			I_6=&\langle\pa^2_1(b\cdot\na u)-b\cdot\na\pa^2_1 u,\pa^2_1 b\rangle+\langle\pa^2_2(b\cdot\na u)-b\cdot\na\pa^2_2 u,\pa^2_2 b\rangle\\
			\leq& \, C\left(\|\pa^2_1 b\|^2_{L^2}\|\na u\|_{L^\infty}+\|\pa^2_1b\|_{L^2}\|\pa_1b\|_{L^4}\|\na\pa_1 u\|_{L^4}\right)\\    &+\langle\pa^2_2b_2\pa_2u,\pa^2_2b\rangle+2\langle\pa_2b_2\pa^2_2 u,\pa^2_2 b\rangle\\
			&+\langle\pa^2_2 b_1\pa_1u_1,\pa^2_2b_1\rangle+2\langle \pa_2b_1\pa_2\pa_1u_1,\pa^2_2 b_1\rangle\\
			&+\langle\pa^2_2 b_1\pa_1u_2,\pa^2_2b_2\rangle+ 2\langle\pa_2b_1\pa_2\pa_1u_2,\pa^2_2b_2\rangle.
		\end{align*}
		By integration by parts, it follows easily that
		\begin{gather*}
			2\langle\pa_2b_1\pa_2\pa_1u_1,\pa^2_2b_1\rangle=2\langle\pa^2_2u_1,\pa_2b_1\pa_1\pa_2b_1\rangle.
		\end{gather*}
		From the above results, by virtue of the divergence-free condition $\diver b=0$ and H\"{o}lder's inequality, the term $I_6$ can be controlled by
		\begin{align*}
			I_6\leq&~C\|b\|_{H^2}\|\pa_1 b\|_{H^1}\|\na u\|_{H^2}+C\|\pa_1\pa_2b_1\|_{L^2}\|\pa_2^2b\|_{L^2}\|\pa_2u\|_{L^\infty}\\
			&+C\|\pa_1b_1\|_{L^4}\|\pa^2_2u\|_{L^4}\|\pa^2_2b\|_{L^2}+C\|\pa^2_2b_1\|_{L^2}\|\pa_1\pa_2b_1\|_{L^2}\|\pa_1u_2\|_{L^\infty}\\
			&+C\|\pa_1\pa_2b_1\|_{L^2}\|\pa_2b_1\|_{L^6}\|\pa_2\pa_1u_2\|_{L^3}+C\|\pa^2_2u_1\|_{L^6}\|\pa_2b_1\|_{L^3}\|\pa_1\pa_2b_1\|_{L^2}+\langle\pa_1u_1,|\pa^2_2b_1|^2\rangle\\
			\lesssim &\, \|b\|_{H^2}\|\pa_1b\|_{H^1}\|\na u\|_{H^2}+\langle\pa_1u_1,\lvert\pa^2_2b_1\rvert^2\rangle.
		\end{align*}
		Moreover, applying Proposition \ref{pr3.2}, we infer that
		\begin{align*}
			\int^t_0 I_6 \, dt' \leq CE_0 E_1^\frac{1}{2}+CE_0(E_{a,+}+E_{a,-})^\frac{1}{2}+CE_0(E_0^\frac{1}{2}+E_0 +E_0^\frac{3}{2})(E_0+E_1).\tag{3.33}\label{3.33}
		\end{align*}
		For the last term $I_7$, it is standard to deduce that
		\begin{align*}
			I_7=-\langle\pa^2_2(u\cdot\na b_1),\pa^2_2b_1\rangle-\langle\pa^2_2(u\cdot\na b_2),\pa^2_2b_2\rangle-\langle\pa^2_1(u\cdot\na b),\pa^2_1b\rangle.\tag{3.34}\label{3.34}
		\end{align*}
		Invoking Lemma \ref{le2.2} for the second and third terms on the right side of \eqref{3.34}, and then expanding the first term, one has that
		\begin{align*}
			I_7 \lesssim&~ \|\na u\|_{H^2}\|  b\|_{H^2}\|\pa_1 b\|_{H^1}-\langle\pa^2_2u_1\pa_1b_1,\pa^2_2 b_1\rangle\\&
			-\langle\pa^2_2 u_2\pa_2b_1,\pa^2_2b_1\rangle-2\langle\pa_2u_1\pa_1\pa_2b_1,\pa^2_2 b_1\rangle-2\langle\pa_2u_2\pa_2^2 b_1,\pa^2_2b _1\rangle.
		\end{align*}
		Using integration by parts and the divergence-free condition, we further estimate $I_7$ as
		\begin{align*}
			I_7\lesssim&~\|b\|_{H^2}\|\na u\|_{H^2}\|\pa_1 b\|_{H^1}+\|\pa^2_2u_1\|_{L^4}\|\pa_1b_1\|_{L^4}\|\pa^2_2 b_1\|_{L^2}\\&+\|\pa_2u_1\|_{L^\infty}\|\pa_1\pa_2b_1\|_{L^2}\|\pa^2_2 b_1\|_{L^2}+\langle\pa_1\pa_2u_1,\pa_2\lvert\pa_2 b_1\rvert^2\rangle+2\langle\pa_1u_1,\lvert\pa^2_2b_1\rvert^2\rangle\\
			\lesssim& ~\|b\|_{H^2}\|\na u\|_{H^2}\|\pa_2 b\|_{H^1}+\langle\pa_2^2u_1,\pa_1\lvert\pa^2_2b_1\rvert^2\rangle+2\langle\pa_1u_1,\lvert\pa^2_2 b_1\rvert^2\rangle\\
			\lesssim&~\|b\|_{H^2}\|\na u\|_{H^2}\|\pa_2 b\|_{H^1}+2\langle\pa_1u_1,\lvert\pa^2_2 b_1\rvert^2\rangle.
		\end{align*}
		With the help of Proposition \ref{pr3.2}, we arrive at
		\begin{align*}
			\int^t_0 I_7 \, dt' \leq CE_0 E_1^\frac{1}{2}+CE_0(E_{a,+}+E_{a,-})^\frac{1}{2}+C(E_0^\frac{1}{2}+E_0 +E_0^\frac{3}{2})(E_0+E_1).\tag{3.35}\label{3.35}
		\end{align*}
		In conclusion, substituting \eqref{3.28}, \eqref{3.30}, \eqref{3.31}, \eqref{3.32}, \eqref{3.33} and \eqref{3.35} into \eqref{3.27} as well as \eqref{3.26}, the Lemma \ref{le3.2} is valid.
		\\
	\end{proof}
	At the end of this section, we establish the estimate for $E_1$.
	\begin{Lemma}\label{le3.3}
		Let $E_{a,\pm}$, $E_0$ and $E_1$ be given by \eqref{2.1}, then the following holds
		\begin{align*}
			E_1(t)=\int^t_0 \|\pa_1 b\|^2_{H^1} \, dt'\leq CE_0+CE_0^\frac{1}{2}E_1^\frac{1}{2} + CE_0^\frac{1}{2}(E_0+E_1) +CE_1^\frac{1}{2}(E_{a,+}+E_{a,-})^\frac{1}{2}.
		\end{align*}
	\end{Lemma}
	\begin{proof}
		From the first equation in \eqref{1.3}, we obtain that
		\begin{align*}
			\pa_1b=\pa_t u +u\cdot\na u +\na p - b\cdot\na b-(\mu+\chi)\De u+2\chi\na^{\perp}w.\tag{3.36}\label{3.36}
		\end{align*}
		Thus, we also divide this proof into two parts, similar to the estimate for $E_0(t)$.
		\paragraph{\bf Part \uppercase\expandafter{\romannumeral1}: $L^2$ Estimate}
		\ \ \ \\
		Multiplying \eqref{3.36} by $\pa_1 b$ and integrating over the whole space $\Rt$, one can infer that
		\begin{align*}
			\|\pa_1b\|^2_{L^2}&=\langle\pa_t u +u\cdot\na u +\na p -(\mu+\chi)\De u-b\cdot\na b + 2\chi\na^{\perp}w,\pa_1b\rangle\\
			&:=K_1 +K_2 +K_3 +K_4,\tag{3.37}\label{3.37}
		\end{align*}
		where
		\begin{align*}
			K_1&=\langle\pa_t u,\pa_1b\rangle,\\
			K_2&=\langle u\cdot\na u-(\mu+\chi)\De u+\na p,\pa_1 b\rangle,\\
			K_3&=-\langle b\cdot\na b,\pa_1 b\rangle,\\
			K_4&=2\chi\langle\na^{\perp}w,\pa_1 b\rangle.
		\end{align*}
		For the first term $K_1$, applying integration by parts and H\"{o}lder's inequality, we easily obtain that
		\begin{align*}
			\int^t_0 K_1 \, dt'=&\int^t_0 \frac{d}{dt}\left(\int_{\Rt} u\cdot\pa_1b \, dx\right) \, dt'+\int^t_0 \int_{\Rt} \pa_1 u\cdot (b\cdot\na)u \, dx \, dt'\\
			&+\int^t_0 \int_{\Rt}  u\cdot(\pa_1 u \cdot\na )b-(u\cdot\na )u\cdot\pa_1 b+\pa_1 u\cdot \pa_1 u \, dx \, dt'\\
			\lesssim&  \sup_{0\leq t'\leq t}\|u\|_{H^2}\|b\|_{H^2}+\int^t_0 \|b\|_{L^\infty}\|\na u\|_{L^2}^2+\|\na u\|^2_{L^2}\, dt'\\
			&+\int^t_0\|u\|_{L^\infty}\|\na u\|_{L^2}\|\pa_1b\|_{L^2} \, dt' +\int^t_0 \int_{\Rt}  u\cdot(\pa_1 u \cdot\na )b \, dx \, dt'.
		\end{align*}
		Noticing that
		\begin{align*}
			\int_{\Rt}  u\cdot(\pa_1u \cdot\na )b \, dx=\int_{\Rt}u_1\pa_1 u_1 \pa_1b_1+u_2\pa_1u_2\pa_2b_2+u_2\pa_1u_1\pa_1b_2+u_1\pa_1u_2\pa_2b_1 \, dx.
		\end{align*}
		Clearly, the first three terms on the right-hand side of the above equation can be controlled by $\|u\|_{L^\infty}\|\na u\|_{L^2}\|\pa_1 b\|_{L^2}$. For the fourth term, using the integration by parts, we have
		\begin{align*}
			\int_{\Rt} u_1\pa_1u_2\pa_2b_1 \, dx &=-\int_{\Rt} \left(\pa_2u_1\pa_1u_2b_1+u_1\pa_1\pa_2u_2b_1 \right) \, dx\\
			&=-\int_{\Rt} (\pa_2u_1\pa_1u_2b_1-u_1\pa_2u_2\pa_1b_1-\pa_1 u_1\pa_2u_2b_1 )\, dx\\
			&\lesssim \|b\|_{L^\infty}\|\na u\|^2_{L^2}+\|u\|_{L^\infty}\|\na u\|_{L^2}\|\pa_1 b\|_{L^2}.
		\end{align*}
		Thus, we arrive at
		\begin{align*}
			\int^t_0 K_1 \, dt' \leq&~ CE_0 +CE_0^\frac{1}{2}(E_0+E_1). \tag{3.38}\label{3.38}
		\end{align*}
		For the term $K_2$, using the divergence-free condition $\diver b=0$ and H\"{o}lder's inequality, we deduce that
		\begin{align*}
			\int^t_0  K_2 \, dt' \lesssim& \int^t_0 \|u\|_{L^\infty}\|\na u\|_{L^2}\|\pa_1b\|_{L^2}+\|\De u\|_{L^2}\|\pa_1b\|_{L^2} \, dt' \\
			\lesssim&\sup_{0\leq t'\leq t}\|u\|_{H^2}\int^t_0\|\na u\|^2_{H^2}+\|\pa_1 b \|^2_{H^1} \, dt'\\
			&~+\left(\int^t_0 \|\na u\|^2_{H^2} \, dt'\right)^\frac{1}{2}\left(\int^t_0 \|\pa_1 b\|^2_{H^1} \, dt' \right)^\frac{1}{2}\\
			\leq& ~CE_0^\frac{1}{2}(E_0+E_1)+CE_0^\frac{1}{2}E_1^\frac{1}{2}.\tag{3.39}\label{3.39}
		\end{align*}
		In addition, invoking Lemmas \ref{le2.4} and \ref{le2.5}, one can deduce that
		\begin{align*}
			\int^t_0 K_3 \, dt' &=-\int^t_0 \int_{\Rt}( b_1\pa_1b\cdot\pa_1b +b_2\pa_2b\cdot \pa_1b )\, dx \, dt'\\
			&\lesssim\int^t_0 \|b_1\|_{L^\infty}\|\pa_1b\|^2_{L^2}+\|b_2\|_{L^\infty_{x_2}L^2_{x_1}}\|\pa_2b\|_{L^2_{x_2}L^\infty_{x_1}}\|\pa_1b\|_{L^2} \, dt'\\
			&\lesssim \int^t_0 \|b\|_{H^2}\|\pa_1b\|_{L^2}^2+\|b_2\|_{L^2}^\frac{1}{2}\|\pa_2 b_2\|_{L^2}^\frac{1}{2}\|\pa_2 b\|_{L^2}^\frac{1}{2}\|\pa_2 \pa_1 b\|_{L^2}^\frac{1}{2}\|\pa_1b\|_{L^2} \, dt'\\
			&\lesssim \sup_{0\leq t'\leq t}\|b\|_{H^2}\int^t_0 \|\pa_1 b\|^2_{H^1} \, dt' \leq CE_0^\frac{1}{2} E_1.\tag{3.40}\label{3.40}
		\end{align*}
		Furthermore, we also have
		\begin{align*}
			\int^t_0 K_4 \, dt' &=2\chi\int^t_0 \int_{\Rt} \pa_1w\pa_1b_2-\pa_2w\pa_1b_1 \, dx \, dt'\\
			&\lesssim \int^t_0 \|w\|_{H^2}\|\pa_1b\|_{H^1} \, dt' \leq CE_0^\frac{1}{2}E_1^\frac{1}{2}. \tag{3.41}\label{3.41}
		\end{align*}
		Therefore, we arrive at
		\begin{align*}
			\int^t_0 \|\pa_1 b\|^2_{L^2} \, dx \leq CE_0+CE_0^\frac{1}{2}E_1^\frac{1}{2} + CE_0^\frac{1}{2}(E_0+E_1).\tag{3.42}\label{3.42}
		\end{align*}
		\paragraph{\bf Part \uppercase\expandafter{\romannumeral2}: Higher order estimate}
		\ \ \ \\
		Applying the differential operator $\pa_i$ to \eqref{1.3}$_1$ and then taking the $L^2$ inner product with $\pa_i\pa_1b$ for $i=1,2$, we shall obtain
		\begin{align*}
			\sum_{i=1}^{2}\|\pa_i\pa_1b\|^2_{L^2}&=\sum_{i=1}^{2}\langle \pa_i\left(\pa_t u +u\cdot\na u +\na p -(\mu+\chi)\De u-b\cdot\na b + 2\chi\na^{\perp}w\right),\pa_i\pa_1b\rangle\\
			&:= K_5 +K_6 + K_7 + K_8,\tag{3.43}\label{3.43}
		\end{align*}
		where
		\begin{align*}
			K_5&=\sum_{i=1}^{2}\langle\pa_i\pa_t u,\pa_i\pa_1 b\rangle,\\
			K_6&=\sum_{i=1}^{2}\langle\pa_i\left(u\cdot\na u +\na p -(\mu+\chi)\De u\right),\pa_i\pa_1 b\rangle,\\
			K_7&=-\sum_{i=1}^{2}\langle\pa_i(b\cdot\na b),\pa_i\pa_1 b\rangle,\\   K_8&=2\chi\sum_{i=1}^{2}\langle\pa_i\na^{\perp}w,\pa_i\pa_1 b\rangle.
		\end{align*}
		Similar to the estimates in \eqref{3.38} and \eqref{3.39}, we can quickly deduce the estimates for $K_5$ and $K_6$ as follows
		\begin{align*}
			\int^t_0 K_5 \, dt'&= \int^t_0\sum_{i=1}^{2}\frac{d}{dt}\langle\pa_iu,\pa_i\pa_1b\rangle+\sum_{i=1}^{2}\langle\pa^2_iu,\pa_1(b\cdot\na u+\pa_1 u-u\cdot\na b)\rangle \, dt'\\
			&\leq CE_0 +CE_0^\frac{1}{2}(E_0 +E_1), \tag{3.44}\label{3.44}
		\end{align*}
		and
		\begin{align*}
			\int^t_0 K_6 \, dt' \leq CE_0^\frac{1}{2}(E_0 +E_1)+CE_0^\frac{1}{2}E_1^\frac{1}{2}.\tag{3.45}\label{3.45}
		\end{align*}
		For the term $K_7$, by applying H\"{o}lder's inequality to treat the case $i=1$ and splitting the term for $i=2$, we shall deduce that
		\begin{align*}
			K_7 \leq&~ C\left(\|\pa_1b\|_{L^6}\|\na b\|_{L^3}+\|b\|_{L^\infty}\|\na\pa_1 b\|_{L^2}\right)\|\pa_1^2b\|_{L^2} -\langle\pa_2b_1\pa_1b_1,\pa_1\pa_2b_1\rangle\\
			&-\langle\pa_2b_2\pa_2b_1,\pa_1\pa_2b_1\rangle-\langle\pa_2b_1\pa_1b_2,\pa_1\pa_2b_2\rangle-\langle\pa_2b_2\pa_2b_2,\pa_1\pa_2b_2\rangle\\
			&-\langle b_1\pa_1\pa_2b_1,\pa_1\pa_2b_1\rangle-\langle b_2\pa_2^2b_1,\pa_1\pa_2b_1\rangle-\langle b_1\pa_1\pa_2b_2,\pa_1\pa_2b_2\rangle\\
			&-\langle b_2\pa_2^2b_2,\pa_1\pa_2b_2\rangle.
		\end{align*}
		Using the divergence-free condition $\pa_1b_1=-\pa_2b_2$, it is trivial that
		\begin{align*}
			\int ^t_0 K_7 \, dt'&\leq C\int^t_0 \|b\|_{H^2}\|\pa_1b\|^2_{H^1} \, dt' -\int^t_0 \int_{\Rt} b_2\pa^2_2 b_1\pa_1\pa_2b_1 \, dx \, dt'\\
			&\lesssim \sup_{0\leq t' \leq t}\|b\|_{H^2}\int^t_0 \|\pa_1b\|^2_{H^1} \, dt'+\left(\int^t_0 \int_{\Rt}\lvert b_2\rvert^2\lvert\pa^2_2b_1\rvert^2 \, dx \, dt'\right)^\frac{1}{2} \left(\int^t_0  \|\pa_1\pa_2b_1\|^2_{L^2} \, dt' \right)^\frac{1}{2}.
		\end{align*}
		Hence, by the definition of $\psi_{\pm}$ and $E_{a,\pm}$, it holds that
		\begin{align*}
			\int^t_0 K_7 \, dt' \leq CE_0^\frac{1}{2}E_1 +CE_1^\frac{1}{2}(E_{a,+}+E_{a,-})^\frac{1}{2}. \tag{3.46}\label{3.46}
		\end{align*}
		Finally, we treat the term $K_8$. By H\"{o}lder's inequality, we deduce that
		\begin{align*}
			\int^t_0 K_8 \, dt' &=2\chi\sum_{i=1}^{2}\int^t_0 \int_{\Rt} (\pa_i\pa_1w\pa_i\pa_1b_2-\pa_i\pa_2w\pa_i\pa_1b )\, dx \, dt'\\
			&\lesssim\int^t_0 \|\nabla^2w\|_{L^2}\|\nabla\pa_1b\|_{L^2} \, dt'\\
			&\lesssim \left(\int^t_0 \|w\|_{H^2}^2 \, dt'\right)^\frac{1}{2} \left(\int^t_0 \|\pa_1 b\|_{H^1}^2 \, dt' \right)^\frac{1}{2}\leq CE_0^\frac{1}{2}E_1^\frac{1}{2}.\tag{3.47}\label{3.47}
		\end{align*}
		Combining the estimates in \eqref{3.42}, \eqref{3.44}, \eqref{3.45}, \eqref{3.46} and \eqref{3.47}, we then complete the proof of Lemma \ref{le3.3}.
		\\
	\end{proof}
	
	\section{\bf Proof of Theorem 1.1 }\label{se4}
	\indent In this section, we mainly focus on the proof of Theorem \ref{th1.1}, which is achieved by applying the bootstrap argument to the energy inequalities obtained in the previous lemmas.

	According to Lemmas \ref{le3.1}-\ref{le3.3}, we have
	\begin{align*}
		E_{a,\pm}(t) &\leq C (E_0+ E_0^\frac{3}{2})(E_0 +E_1) + C E_0^\frac{1}{2} E_{a,\pm} +C E_0 E_{a,\pm}^\frac{1}{2},\\
		E_0(t)&\leq C E_0(0)+CE_0E_1^\frac{1}{2}+E_0(E_{a,+}+E_{a,-})^\frac{1}{2} +C(E_0^\frac{1}{2}+E_0+E_0^\frac{3}{2})(E_0+E_1),\\
		E_1(t)&\leq CE_0+CE_0^\frac{1}{2}E_1^\frac{1}{2} + CE_0^\frac{1}{2}(E_0+E_1) +CE_1^\frac{1}{2}(E_{a,+}+E_{a,-})^\frac{1}{2}.
	\end{align*}
	Applying Young's inequality to the above inequalities, there exists a constant $\widetilde{C}\geq 1$ such that for any $t>0$,
	\begin{align*}
		E_{a,\pm}(t)&\leq \widetilde{C}\left(E_0^\frac{3}{2}+E_0^2+E_1^2 +E_0^\frac{5}{2}+E_1^\frac{5}{2}+E_{a,\pm}^\frac{3}{2}\right)\\
		&\leq \widetilde{C}\left(E_{total}^\frac{3}{2}(t)+E_{total}^2(t)+E_{total}^\frac{5}{2}(t)\right),
	\end{align*}
	and
	\begin{align*}
		E_0(t) &\leq \widetilde{C} \left(E_0(0)+E_0^\frac{3}{2} +E_1^\frac{3}{2}+E_0^2+E_1^2+E_0^\frac{5}{2}+E_1^\frac{5}{2}+E_{a,+}+E_{a,-}\right)\\
		&\leq \widetilde{C} \left(E_{total}(0)+E_{total}^\frac{3}{2}(t)+E_{total}^2(t)+E_{total}^\frac{5}{2}(t)\right),
	\end{align*}
	In addition, using the concavity of the function $x^k(0< k < 1)$ and Jensen's inequality, we infer that
	\begin{align*}
		E_0^\frac{1}{2}E_1^\frac{1}{2}&\leq \widetilde{C}\left(E_{total}^\frac{1}{2}(0)+E_{total}^\frac{3}{4}(t)+E_{total}(t)+E_{total}^\frac{5}{4}(t)\right)E_1^\frac{1}{2}\\
		&\leq \widetilde{C}\left(E_{total}^\frac{3}{4}(0)+E_{total}^\frac{5}{4}(t)+E_{total}^\frac{3}{2}(t)+E_{total}^\frac{7}{4}(t)\right),\\
		E_{a,\pm}^\frac{1}{2}E_1^\frac{1}{2}&\leq \widetilde{C} \left(E_{total}^\frac{3}{4}(t)+E_{total}(t)+E_{total}^\frac{5}{4}(t)\right)E_1^\frac{1}{2}\\
		&\leq \widetilde{C}\left(E_{total}^\frac{5}{4}(t)+E_{total}^\frac{3}{2}(t)+E_{total}^\frac{7}{4}(t)\right).
	\end{align*}
	Hence,
	\begin{align*}
		E_1(t)&\leq \widetilde{C}\left( E_0+E_0^\frac{3}{2}+E_1^\frac{3}{2}+E_0^\frac{1}{2}E_1^\frac{1}{2}+E_{a,\pm}^\frac{1}{2}E_1^\frac{1}{2}\right)\\
		&\leq \widetilde{C}\left(E_{total}(0)+E_{total}^\frac{3}{4}(0)+E_{total}^\frac{5}{2}(t)+E_{total}^\frac{5}{4}(t)+E_{total}^\frac{3}{2}(t)+E_{total}^2(t)+E_{total}^\frac{7}{4}(t)\right).
	\end{align*}
	Based on the above derivation, we finally arrive at
	\begin{equation}\label{4.2}
		E_{total}(t)\leq C \left(E_{total}(0)+E_{total}^\frac{3}{4}(0)+E_{total}^\frac{5}{4}(t)+ E_{total}^\frac{3}{2}(t)+ E_{total}^\frac{7}{4}(t)+E_{total}^2(t)+
		E_{total}^\frac{5}{2}(t)\right)
	\end{equation}
	for some constant $C\geq1$.\\
	The local well-posedness of solutions to the \emph{Cauchy} problem \eqref{1.3} can be
	established by the standard method in \cite{Majda2001}. Then we first assume that
	\begin{equation}
		E_{total}(t) \leq \frac{1}{16 C^4}.
	\end{equation}
	Under assumption \eqref{1.5}, we choose $\epsilon$ sufficiently small, namely
	\begin{align*}
		\|u_0\|_{H^2}+\|w_0\|_{H^2}+\|b_0\|_{H^2} \leq \epsilon := \frac{1}{2^8C^4}.
	\end{align*}
	Then for any $t>0$ we have
	\begin{align*}
		E_{total}(t) &\leq C\left(\frac{1}{2^{12}C^6}+\frac{1}{2^{16} C^8} +\frac{1}{2^5 C^5} +\frac{1}{2^6 C^6}+\frac{1}{2^7 C^7}+\frac{1}{2^8 C^8}+\frac{1}{2^{10} C^{10}}\right)\\
		&\leq \frac{62}{1024 C^4} \leq \frac{1}{16C^4}.
	\end{align*}
Let $T_{max}$ be the lifespan of solutions to the \emph{Cauchy} problem \eqref{1.3} by
\begin{equation*}
T_{max}:=\sup\left\{t: \sup_{0\leq s\leq t}E_{total}(s)\leq \epsilon\right\}.
\end{equation*}
	Combining the bootstrapping argument with the fact that $\epsilon$ is sufficiently small, we can extend the solution up to $T_{max}=\infty$. \\
Consequently, for any time $t > 0$, we conclude that
	\begin{align*}
		&\quad\|u(t)\|^2_{H^{2}({\mathbb{R}^2})}+\|b(t)\|^2_{H^{2}({\mathbb{R}^2})}+\|w(t)\|^2_{H^{2}({\mathbb{R}^2})}\\
		&+\lambda\int_{0}^{t} \left(\|\nabla u(t')\|^2_{H^{2}({\mathbb{R}^2})}+\|w(t')\|^2_{H^2(\mathbb{R}^2)}\right) \, dt' +\int_{0}^{t} \|\partial_{1}b(t')\|^2_{H^{1}({\mathbb{R}^2})}\, dt' \leq \epsilon.
	\end{align*}
	At this point, we have completed the proof of Theorem \ref{th1.1}.
	\section*{\bf Acknowledgements}

	Chengfei Ai is supported by  Yunnan Fundamental Research Projects (grant No. 202501AU070056). Xiangyang Duan is supported by the Graduate Research and Innovation Fund of Yunnan University (grant No. KC-262617107). Zhong Tan is supported by the National Natural Science Foundation of China (grant No. 12231016).
	
	\bigskip
	
	{\bf Data Availability:} Data sharing is not applicable to this article.
	
	\bigskip
	
	{\bf Conflict of interest:} This work does not have any conflicts of interest.

\end{document}